\documentclass[11pt,reqno]{amsart}
\usepackage[T1]{fontenc}
\usepackage{lmodern}
\usepackage[a4paper,textwidth=15.2cm,textheight=22.6cm]{geometry}
\usepackage{amssymb,mathtools}
\usepackage{enumitem}
\usepackage{booktabs,array}
\usepackage{float}
\usepackage[colorlinks=true,linkcolor=black,citecolor=black,urlcolor=black,pdfencoding=auto]{hyperref}
\theoremstyle{plain}
\newtheorem{theorem}{Theorem}[section]
\newtheorem{lemma}[theorem]{Lemma}
\newtheorem{proposition}[theorem]{Proposition}
\newtheorem{corollary}[theorem]{Corollary}
\theoremstyle{definition}
\newtheorem{definition}[theorem]{Definition}

\theoremstyle{remark}
\newtheorem{remark}[theorem]{Remark}
\numberwithin{equation}{section}
\numberwithin{table}{section}
\newcommand{\Q}{\mathbb{Q}}\newcommand{\Z}{\mathbb{Z}}\newcommand{\F}{\mathbb{F}}
\newcommand{\cl}[1]{[#1]}
\newcommand{\sq}{F^{\times 2}}
\newcommand{\Gal}{\operatorname{Gal}}
\newcommand{\Br}{\operatorname{Br}}
\newcommand{\im}{\operatorname{Im}}
\newcommand{\cd}{\operatorname{cd}}
\newcommand{\chr}{\operatorname{char}}
\newcommand{\eps}{\varepsilon}
\newcommand{\OO}{\mathcal{O}}
\newcommand{\mm}{\mathfrak{m}}

\begin{document}
\title[Galois Demushkin groups of rank 3]{Classification of Galois Demushkin groups of rank 3}

\author{J\'an Min\'a\v{c}}
\address{Department of Mathematics, Western University, London, Ontario, Canada N6A 5B7}
\email{minac@uwo.ca}

\author{Nguy\~{\^e}n Duy T\^an}
\address{Faculty of Mathematics and Informatics, Hanoi University of Science and Technology, 1 Dai Co Viet Road, Hanoi, Vietnam}
\email{tan.nguyenduy@hust.edu.vn}

\author{Nguy\~{\^e}n Xu\^an Th\d{o}}
\address{Faculty of Mathematics and Informatics, Hanoi University of Science and Technology, 1 Dai Co Viet Road, Hanoi, Vietnam}
\email{tho.nguyenxuan1@hust.edu.vn}

\thanks{The first author is partially supported by the Natural Sciences and Engineering Research Council of Canada (NSERC) grant R0370A01. The second and third authors are supported by the Vietnam National Foundation for Science and Technology Development (NAFOSTED) under grant number 101.04-2023.21.}


\begin{abstract}
Let $F$ be a field whose maximal pro-$2$ Galois group $G_F(2)$ is a Demushkin group of rank $3$.
We prove that $2$ is not a square in $F$. By the classification of Demushkin groups, due to Demushkin, Serre and Labute, this means that $G_F(2)$ is isomorphic to $G_{\Q_2}(2)=\langle x,y,z\mid x^2y^4[y,z]=1\rangle$. 
Thus exactly one of the infinitely many Demushkin groups of rank $3$ is the maximal pro-$2$ Galois group of a field, namely the group computed by Serre in 1963. This answers in rank $3$ a question which goes back to Jacob
and Ware and to Ware and the first author. The proof compares the square classes of explicitly related elements of $F$, using only the Steinberg relation and the existence of points on conics.

Combined with a theorem of Koenigsmann and Strommen, the result gives a description of all such fields: they are the fields which admit a $2$-henselian valuation $v$ with residue field $\F_2$ such that $v(2)$ is the smallest positive element of the value group $\Gamma_v$ and
$[\Gamma_v:2\Gamma_v]=2$. In this sense the result is anabelian: the abstract pro-$2$ group determines the $2$-adic arithmetic of the field. We also give a direct proof that the rational numbers have the same square classes and quaternion symbols in $F$ as in $\Q_2$, and we show that no Demushkin group of rank $3$ is an absolute Galois group. As a consequence, if the Witt ring of $F$ is isomorphic to that of $\Q_2$, then $\sqrt{-1}\not\in F$ and \(F(\sqrt{-1}) \) contains no primitive $8$-th root of unity, which answers a question of Jacob and Ware.
\end{abstract}

\maketitle

\section{Introduction}\label{sec:intro}

\subsection{Demushkin groups}
Let $p$ be a prime number. A pro-$p$ group $G$ is called a \emph{Demushkin group} if $H^1(G,\F_p)$ is finite, $H^2(G,\F_p)$ has dimension $1$ over $\F_p$, and the cup product
\[ H^1(G,\F_p)\times H^1(G,\F_p)\longrightarrow H^2(G,\F_p) \]
is a non-degenerate bilinear form. The dimension of $H^1(G,\F_p)$, which is the minimal number of generators of $G$, is called the \emph{rank} of $G$.

These groups arose in the work of Demushkin \cite{De1,De2} on the Galois group $G_K(p)$ of the maximal $p$-extension of a $p$-adic field $K$. When $K$ contains a primitive $p$-th root of unity, $G_K(p)$ has \[ [K:\Q_p]+2 \]
generators and one defining relation, and Demushkin determined this relation in most cases. Serre \cite{Se} introduced the cohomological definition above, showed that the groups $G_K(p)$ are Demushkin groups, and determined the relation in a case which had remained open, that of $p=2$ and odd rank. In particular,
\begin{equation}\label{eq:Q2}
G_{\Q_2}(2)\;\cong\;\bigl\langle x,y,z \bigm| x^2y^4[y,z]=1\bigr\rangle ;
\end{equation}
see also \cite[Ch.~II, \S5.6]{SeCG}. The classification of all Demushkin groups was completed by Labute in his thesis (Harvard, 1965), published as \cite{La}, and independently by Demushkin \cite{De3} in the last remaining case: a Demushkin group is determined up to isomorphism by its rank and by the image of a canonical character $\chi_G\colon G\to\Z_p^\times$.

For odd $p$ the cup product is alternating, so the rank is even. Hence the Demushkin groups of rank~$3$ are pro-$2$ groups, and by the classification they are the groups
\begin{equation}\label{eq:Df}
D_f=\bigl\langle x,y,z \bigm| x^2y^{2^f}[y,z]=1\bigr\rangle,\qquad f\in\{2,3,4,\dots\}\cup\{\infty\},
\end{equation}
where $y^{2^\infty}$ is read as $1$ and $[y,z]=y^{-1}z^{-1}yz$. These groups are pairwise non-isomorphic, and $D_2\cong G_{\Q_2}(2)$ by~\eqref{eq:Q2}.

\subsection{The problem}
Demushkin groups occupy a central place in the Galois theory of arbitrary fields. Apart from the group of order $2$, they are precisely the pro-$p$ Poincar\'e duality groups of dimension $2$ \cite[Ch.~I, \S4.5]{SeCG}, and according to the Elementary Type Conjecture they are, together with $\Z_p$ and, for $p=2$, the group of order $2$, the building blocks from which every finitely generated maximal pro-$p$ Galois group $G_F(p)$ of a field $F$ containing a primitive $p$-th root of unity is obtained by free products and certain semidirect products; see the survey \cite{Ef25} and the references given there. For $p=2$ this picture has its origin in the theory of Witt rings of quadratic forms. Jacob and Ware \cite{JW89} translated the conjectural classification of finitely generated Witt rings into a recursive description of the groups $G_F(2)$, in which the groups of dyadic local fields appear as the basic local factors, and in \cite{JW91} they studied the realisation of these factors. Closely related is the theory of $W$-groups \cite{MS90,MS96}, which shows that the Witt ring of $F$ is encoded in a small quotient of $G_F(2)$ under the assumption that we know whether  $\sqrt{-1}$ is in $F$ or not; see also \cite{LLMS} for a characterisation of Demushkin groups among the groups $G_F(p)$ in terms of Galois modules, and \cite{Ko98,Ef98} for the groups $G_F(p)$ of small rank.

In all this work one basic question has remained unanswered: \emph{which Demushkin groups occur as $G_F(p)$?} All known examples of finite rank at least $3$ come from $p$-adic fields.
The question whether there are others goes back to Jacob and Ware \cite[p.~395]{JW89} and to Ware and the first author \cite[p.~339]{MW92}; it was put in the following form by Efrat \cite{Ef03}.
\begin{itemize}[leftmargin=1.2cm]
\item[(Q1)] Let $F$ be a field containing a primitive $p$-th root of unity such that $G_F(p)$ is a Demushkin group of rank at least $3$. Is $F$ \emph{arithmetically Demushkin}, that is, does $F$ carry valuations which make it resemble a $p$-adic field? (The definition is recalled in Section~\ref{sec:val}.)
\item[(Q2)] Let $F$ contain a primitive $p$-th root of unity, and suppose that $G_F(p)$ is a Demushkin group of finite rank at least $3$. Is $G_F(p)$ isomorphic to $G_K(p)$ for some finite extension $K$ of $\Q_p$ containing a primitive $p$-th root of unity?
\end{itemize}
Efrat answered both questions affirmatively under the additional hypothesis that $F$ already carries a valuation with non-$p$-divisible value group whose decomposition field does not contain all roots of unity of $p$-power order \cite[Theorems~6.3 and~7.3]{Ef03}.
Koenigsmann and Strommen \cite{KS} stated (Q2) as a conjecture, together with a precise conjecture on the valuation to be expected in (Q1), and obtained the first unconditional result in this direction: if $G_F(2)\cong G_{\Q_2}(2)$, then $F$ carries a $2$-henselian valuation with residue
field $\F_2$ which behaves like the $2$-adic valuation \cite[Theorem~1]{KS}. Both questions are discussed, as conjectures, in \cite[\S\S11--12]{Ef25}. The finiteness of the rank is essential: Demushkin groups of rank $\aleph_0$ occur as maximal pro-$p$ Galois groups of fields which are far from local fields \cite{MW91,MW92}.

The groups $G_K(p)$ of $p$-adic fields $K$ containing a primitive $p$-th root of unity have rank $[K:\Q_p]+2\ge3$, and the value $3$ is attained
only for $K=\Q_2$. Thus rank~$3$ is the first case of the problem, and there it takes a particularly sharp form. The infinitely many groups $D_f$ of \eqref{eq:Df} have the same cohomology ring with coefficients in $\F_2$. For a field $F$ with $G_F(2)\cong D_f$, the Witt ring of $F$, its $W$-group, and the system of norm groups of its quadratic extensions, taken modulo squares, do not depend on $f$. The known cohomological restrictions on maximal pro-$p$ Galois groups do not help either: for instance, for every Demushkin group every defined higher Massey product contains zero \cite[Theorem 4.3]{MT17}. Only $D_2$ is known to occur.

From now on, we assume that Demushkin groups are pro-2  groups. 
\subsection{Results} 
Throughout the paper, $F(2)$ denotes the maximal $2$-extension of a field $F$. Therefore $F(2)$ is the compositum of all finite Galois extensions of $2$-power degree inside a separable closure, and $G_F(2)=\Gal(F(2)/F)$. The main result of our paper is the following theorem.

\begin{theorem}\label{thm:A}
Let $F$ be a field such that $G_F(2)$ is a Demushkin group of rank $3$. Then $2$ is not a square in $F$.
\end{theorem}

Recall that if ${\rm char}(F)=2$ then $G_F(2)$ is a free pro-2 group \cite[Ch.~II, \S2.2]{SeCG}. Thus if  $G_F(2)$ is Demushkin then $F$ is of characteristic different from $2$. In this case, the character $\chi_{G_F(2)}$ is the $2$-adic cyclotomic character, and for $G_F(2)\cong D_f$ one has $f\ge3$ if and only if $\sqrt2\in F$ (Lemma~\ref{lem:f2}). Therefore Theorem~\ref{thm:A} is equivalent to the following statement.

\begin{theorem}\label{thm:B}
Let $F$ be a field such that $G_F(2)$ is a Demushkin group of rank $3$. Then
\[ G_F(2)\;\cong\; G_{\Q_2}(2)=\bigl\langle x,y,z\bigm| x^2y^4[y,z]=1\bigr\rangle . \]
Consequently, for $3\le f\le\infty$ the Demushkin group $D_f$ is not isomorphic to the maximal pro-$2$ Galois group of any field.
\end{theorem}

In other words, among the Demushkin groups of rank $3$ exactly one is a Galois group of a maximal $2$-extension. This answers (Q2) in rank~$3$. Together with the theorem of Koenigsmann and Strommen it leads to a complete description of the fields in question.

\begin{theorem}\label{thm:C}
For a field $F$ the following conditions are equivalent.
\begin{enumerate}[label=\textup{(\roman*)}]
\item $G_F(2)$ is a Demushkin group of rank $3$.
\item $G_F(2)\cong G_{\Q_2}(2)$.
\item $\chr F\neq2$ and the Witt ring of $F$ is isomorphic to the Witt ring of $\Q_2$.
\item There is a valuation $v$ on $F$, with value group $\Gamma_v$, such that
  \begin{enumerate}[label=\textup{(\alph*)}]
  \item $v$ is $2$-henselian,
  \item the residue field of $v$ is $\F_2$,
  \item $v(2)$ is the smallest positive element of $\Gamma_v$, and
  \item $[\Gamma_v:2\Gamma_v]=2$.
  \end{enumerate}
\end{enumerate}
\end{theorem}

The implication (ii)$\Rightarrow$(iv) is \cite[Theorem~1]{KS}; the new implications are (i)$\Rightarrow$(ii), which is Theorem~\ref{thm:B}, and with it (iii)$\Rightarrow$(ii) and (i)$\Rightarrow$(iv). For (iv)$\Rightarrow$(i) we give a short direct argument. A field satisfying these conditions will be called a \emph{Demushkin field of rank $3$}. Examples
are $\Q_2$, its subfield $\overline{\Q}\cap\Q_2$, and fields which are not complete, or not of rank one, or not henselian (Remark~\ref{rem:examples}).

\begin{theorem}\label{thm:D}
Let $F$ be a Demushkin field of rank $3$. Then the natural map $\Q^\times\to F^\times/F^{\times2}$ induces an isomorphism
\[ \Q_2^\times/\Q_2^{\times2}\;\xrightarrow{\ \sim\ }\;F^\times/F^{\times2} \]
which transforms the Hilbert symbol of $\Q_2$ into the quaternion symbol of $F$. In particular, the classes of $-1$, $2$ and $5$ form a basis of $F^\times/F^{\times2}$, and a rational number is a square in $F$ if and only if it is a square in $\Q_2$.
\end{theorem}

For fields with $G_F(2)\cong G_{\Q_2}(2)$ this is contained in \cite[Proposition~3.10]{KS}, where it is proved by means of the algebraic part $F\cap\overline\Q$ of $F$ and the theorem of Albert, Brauer, Hasse and Noether. In Section~\ref{sec:rational} we give a direct proof by the method used for Theorem~\ref{thm:A}.

\begin{corollary}\label{cor:abs}
No Demushkin group of rank $3$ is isomorphic to the absolute Galois group of a field.
\end{corollary}

\begin{corollary}\label{cor:efrat}
Every Demushkin field of rank $3$ is arithmetically Demushkin. 
\end{corollary}
Thus questions \textup{(Q1)} and \textup{(Q2)} have affirmative answers in rank~$3$; in particular, Conjecture~$2$ of \cite{KS} holds for Demushkin groups of rank~$3$.
\begin{corollary}\label{cor:W}
Let $F$ be a field of characteristic different from $2$ whose $W$-group is isomorphic to the $W$-group of $\Q_2$, a group of order $2^8$. Then $G_F(2)\cong G_{\Q_2}(2)$, and $F$ carries a valuation as in Theorem~\ref{thm:C}\textup{(iv)}.
\end{corollary}

Corollary~\ref{cor:W} shows that the conclusion of \cite[Theorem~1]{KS} can indeed be drawn from a small finite quotient of $G_F(2)$, as stated in \cite[Remark~4.16]{KS}; see Remark~\ref{rem:416}.

\begin{corollary}\label{cor:witt}
Let $F$ be a field of characteristic different from $2$. Suppose that the Witt ring $W(F)$ is isomorphic to $W(\Q_2)$, or that the $W$-group of $F$ is isomorphic to the $W$-group of $\Q_2$. Then $\sqrt{-1}\notin F$, and the classes of $-1$, $2$ and $5$ form a basis of $F^\times/F^{\times2}$. Thus every element of $F^\times$ is, up to a square, one of $\pm1,\pm2,\pm5,\pm10$, and a rational number is a square in $F$ if and only if it is a square in $\Q_2$.
\end{corollary}

An isomorphism $W(F)\cong W(\Q_2)$ is an abstract isomorphism of rings. It does not say which square classes of $F$ correspond to the classes of $2$ and $5$, or even that $2$ is not a square in $F$: the automorphisms of $W(\Q_2)$ permute the classes of $2$, $5$ and $10$ (Remark~\ref{rem:autW}). Corollary~\ref{cor:witt} shows that the field itself decides.

\begin{remark}\label{rem:JW}
Let $F$ be a field of characteristic different from $2$, let $\zeta_8$ be a primitive $8$-th root of unity, and put $i=\zeta_8^2$, so that $i^2=-1$. Then
\[ \zeta_8\in F(i)\iff \sqrt2\in F\ \text{ or }\ \sqrt{-2}\in F . \]
Indeed, $(1+i)^2=2i=2\zeta_8^2$, so $s=(1+i)/\zeta_8$ satisfies $s^2=2$. Since $1+i\in F(i)$, we have $\zeta_8\in F(i)$ if and only if $\sqrt2\in F(i)$. If $i\in F$, then $\sqrt{-2}=\pm i\sqrt2$, and both sides say that $\sqrt2\in F$. If $i\notin F$, then an element of $F^\times$ is a square in $F(i)$ if and only if it lies in $F^{\times2}\cup-F^{\times2}$, because $(x+yi)^2=x^2-y^2+2xyi$; so $\sqrt2\in F(i)$ if and only if $2$ or $-2$ is a square in $F$.

Jacob and Ware asked whether $F(i)$ fails to contain an $8$-th root of unity when $W(F)\cong W(\Q_2)$ \cite[p.~380]{JW89}. By Corollary~\ref{cor:witt} the classes of $-1$ and $2$ are independent, so neither $2$ nor $-2$ is a square in $F$. Hence the answer is positive: $\zeta_8\notin F(i)$, and $[F(\zeta_8):F]=4$.
\end{remark}

\subsection{The anabelian point of view}
Theorems~\ref{thm:B} and~\ref{thm:C} are statements of anabelian type: an abstract pro-$2$ group, given only up to isomorphism, determines a substantial part of the arithmetic of the field.
The family \eqref{eq:Df} contains infinitely many candidates, and all of them look alike from the point of view of cohomology and of quadratic forms. Nevertheless only one of them is the maximal pro-$2$ Galois group of a field, namely the group $G_{\Q_2}(2)$ computed by Serre in 1963. 
Moreover, every field with this group carries a valuation which makes it resemble $\Q_2$, and the rational numbers have the same square classes in it as in $\Q_2$ (Theorem~\ref{thm:D}). In this sense the abstract group $D_2$ remembers the prime $2$ and the $2$-adic valuation.

Results of this kind have a long history. Artin and Schreier \cite{AS27} characterised real closed fields as the fields whose absolute Galois group has order~$2$. 
Neukirch \cite{Ne69} showed that the absolute Galois group of a $p$-adic field determines the prime~$p$ and the basic invariants of the field, and Pop \cite{Pop88} proposed a Galois characterisation of 
$p$-adically closed fields. 
It was proved by Efrat \cite{Ef95} for odd $p$ and by Koenigsmann \cite{Ko95b} in general: a field whose absolute Galois group is isomorphic to $G_{\Q_p}$ is $p$-adically closed of $p$-rank one. Here one cannot hope for more, since non-isomorphic $p$-adic fields may have isomorphic absolute Galois groups \cite{JR79}; with the ramification filtration added, the field is determined \cite{Mo97}. 
Koenigsmann's characterisation is one of the ingredients of his proof of the birational section conjecture over $p$-adic fields \cite{Ko05}, and Pop \cite{Pop10} proved a $\Z/p$ meta-abelian form of the birational $p$-adic section conjecture for curves, which uses only a small quotient of the absolute Galois group. Koenigsmann and Strommen \cite{KS} place their work in this context: the aim is to recover $p$-adic valuations from the much smaller group $G_F(p)$, or even from a finite quotient of it. 
The main tool throughout is the construction of valuations from rigid elements; see \cite{Ko95,EK98,Ef99,Ef06}.

Theorem~\ref{thm:C} is a pro-$2$ analogue of the theorem of Efrat and Koenigsmann for $p=2$.
The absolute Galois group is replaced by its maximal pro-$2$ quotient, and correspondingly the conclusion is weaker in a precise way. The group forces the existence of a $2$-henselian valuation $v$ with residue field $\F_2$, with $v(2)$ the smallest positive value, and with $[\Gamma_v:2\Gamma_v]=2$, in place of a henselian valuation whose value group is a $\Z$-group. By
Corollary~\ref{cor:W}, even the quotient of order $2^8$ of $G_F(2)$ suffices.

\subsection{Where the difficulty lies}
Theorem~\ref{thm:A} is a statement about a single square root, and its proof is short. It may therefore be useful to explain why it was not found earlier. Three obstacles stand in the way.

First, the groups $D_f$ cannot be separated by the usual invariants. Their cohomology rings with coefficients in $\F_2$ coincide, and so do the Witt rings, the $W$-groups and the norm groups of quadratic extensions modulo squares, identified through the common cup product; every defined Massey product contains zero. Any proof must therefore use the field itself, and not only the data which are usually extracted from $G_F(2)$.

Second, the valuation-theoretic approach is circular here. The methods of rigid elements produce a $2$-henselian valuation once one knows enough about the square classes, and in \cite{KS} this knowledge is obtained from the hypothesis $G_F(2)\cong G_{\Q_2}(2)$, through the algebraic part of $F$ and global class field theory. For the groups $D_f$ with $f\ge3$ there is no model field to compare with. Another source of this arithmetic input would be
needed before the construction of the valuation could start.

Third, the formal properties of the quaternion symbol are not enough. There are fields containing $\sqrt2$ which carry a symbol of the same shape, satisfying the Steinberg relation and all the other formal properties used below (Remark~\ref{rem:imit}). Hence an argument which only manipulates symbols cannot succeed. One has to produce elements of $F$ with
prescribed square classes, and the difficulty is to know which elements to produce.

\subsection{About the proof}
The proof of Theorem~\ref{thm:A} uses no cohomology beyond the definitions, no valuations and no class field theory. Since the groups $D_f$ cannot be distinguished by the invariants mentioned above, the proof must use the field $F$ itself. It does so through two facts only.
Let $V=F^\times/F^{\times2}$ and let $b\colon V\times V\to\F_2$ be the pairing given by the cup product, so that $b(\cl u,\cl w)=0$ if and only if the quaternion algebra $(u,w)_F$ splits.
\begin{itemize}
\item[(a)] $b(\cl x,\cl{1-x})=0$ for all $x\ne0,1$ (the Steinberg relation).
\item[(b)] Conversely, if $p,q\in V$ and $b(-p,q)=0$, then, apart from two degenerate cases, there exist elements $x\in F$ with $\cl x=p$ and $\cl{1+x}=q$ (because a conic with one rational point has many).
\end{itemize}
The first step is to bring $b$ to a transparent form. In odd rank one has $b(-1,-1)\ne0$ for formal reasons. Hence $V=\{\pm1\}\times H$, where $H$ is the group of classes of sums of two squares, and $b$ is the orthogonal sum of the form $\langle1\rangle$ on $\{\pm1\}$ and of the non-degenerate alternating form on $H\cong\F_2^2$ (Lemma~\ref{lem:formula}). In these terms,
(a) becomes a rule for three elements with $X+Y+Z=0$: their components in $\{\pm1\}$ coincide if and only if their components in $H$ are pairwise distinct (Lemma~\ref{lem:tri}, this is the key lemma).

The proof has two ingredients. A norm conic, through (b), supplies infinitely many elements of one prescribed type; a point of the unit circle then supplies additions whose pairing equations are incompatible. The symmetry $x\mapsto1/x$ connects the two.

Assume now that $2$ is a square. By (b) there are elements $x$ which are sums of two squares while $1+x$ is not, with prescribed distinct non-trivial components $c$ and $a$ in $H$. For such an $x$ the class of $x-1$ can take only two values (Lemma~\ref{lem:dich}), and the substitution $x\mapsto1/x$ exchanges the two possibilities, at the price of replacing $a$ by $ac$ (Lemma~\ref{lem:inv}). It therefore suffices to show that one of the two values never occurs. This is done by comparing $x$ with an auxiliary element
$h=(1-t^2)/(1+t^2)$, a point of the unit circle for which $1+h$ and $1-h$ have the component $a$ (Lemmas~\ref{lem:circle} and~\ref{lem:key}). The hypothesis that $2$ is a square enters in Lemma~\ref{lem:dich} and in these two lemmas (Remark~\ref{rem:where2}).

Elements $x$ of the kind just described occur, for a different purpose, in the norm computations of \cite[Appendices~A and~B]{KS}. What is new here is their use against the hypothesis $\sqrt2\in F$, the auxiliary element $h$, which exists precisely because of this hypothesis, and the symmetry $x\mapsto 1/x$, which reduces the argument to a short list of three-term relations in one variable. Such elements cannot be avoided: there are number fields carrying a symbol with all the formal properties of $b$, satisfying (a) and containing $\sqrt2$, for which only (b) fails (Remark~\ref{rem:imit}).

\subsection{Organisation}
Section~\ref{sec:prelim} recalls the classification of Demushkin groups of rank $3$ and the translation into field theory. Section~\ref{sec:pairing} contains the description of the pairing $b$. Theorem~\ref{thm:A} is proved in Section~\ref{sec:proof}. In Section~\ref{sec:cons} we deduce Theorem~\ref{thm:B}, the equivalence of \textup{(i)}--\textup{(iii)} in Theorem~\ref{thm:C}, and Corollary~\ref{cor:W}. Section~\ref{sec:rational} is devoted to Theorem~\ref{thm:D} and Corollary~\ref{cor:witt}, and Section~\ref{sec:val} to valuations: the rest of Theorem~\ref{thm:C} and Corollaries~\ref{cor:abs} and~\ref{cor:efrat}. Section~\ref{sec:final} contains further remarks.

\section{Demushkin groups of rank 3 and fields}\label{sec:prelim}

\subsection{The classification in rank 3}
Let $G$ be a Demushkin pro-$2$ group of rank $n$. We recall the facts we need from \cite{Se,La}; see also \cite[Ch.~III, \S9]{NSW}. If $G$ is finite, then  $G$ has order $2$. If $G$ is infinite, then $G$ is a Poincar\'e duality group of dimension $2$; in particular $\cd G=2$, so that $G$ is torsion-free, and every open subgroup of index $d$ is a Demushkin group of rank $2+d(n-2)$. There is a unique continuous character
\[ \chi_G\colon G\longrightarrow\Z_2^\times \]
such that the canonical maps $H^1(G,\Z/2^j(\chi_G))\to H^1(G,\Z/2)$ are surjective for all $j\ge1$, where $\Z/2^j(\chi_G)$ denotes $\Z/2^j$ with $G$ acting through $\chi_G$. Put $U_f=1+2^f\Z_2$ for an integer $f\ge2$, and $U_\infty=\{1\}$.

Commutators are $[x,y]=x^{-1}y^{-1}xy$.

\begin{theorem}[Serre \cite{Se}, Labute \cite{La}]\label{thm:classification}
A pro-$2$ group $G$ is a Demushkin group of rank $3$ if and only if $G\cong D_f$ for some $f\in\{2,3,\dots\}\cup\{\infty\}$, where $D_f$ is the group \eqref{eq:Df}. Moreover
\[ \im(\chi_{D_f})=\{\pm1\}\times U_f , \]
so that $f$ is determined by $G$.
\end{theorem}

\subsection{Maximal pro-2 Galois groups}
Let $F$ be a field. If $\chr F=2$, then $G_F(2)$ is a free pro-$2$ group
\cite[Ch.~II, \S2.2]{SeCG}, hence $H^2(G_F(2),\F_2)=0$ and $G_F(2)$ is not a Demushkin group. Assume that $\chr F\ne2$. We put
\[ V=V_F=F^\times/\sq , \]
and sometimes consider $V$ as an elementary abelian 2-group or a vector space over $\F_2$. We write $\cl u$ for the class of $u\in F^\times$ in $V$, and $u\sim w$ if $\cl u=\cl w$. We write $V$ multiplicatively and set $-v=\cl{-1}v$ for $v\in V$. By Kummer theory we can identify $H^1(G_F(2),\F_2)=V$.
The field $F(2)$ has no quadratic extensions: if $t\in F(2)$, choose a finite Galois extension $L$ of $F$ of $2$-power degree inside $F(2)$ containing $t$; adjoining the square roots of all conjugates of $t$ to $L$ gives again a Galois extension of $F$ of $2$-power degree, so $\sqrt t\in F(2)$. 
Hence $H^1(G_{F(2)},\F_2)=0$ and by the five-term exact sequence of the extension \( 1\to G_{F(2)}\to G_F\to G_F(2)\to 1\)  the inflation map from $H^2(G_F(2),\F_2)$ to $H^2(G_F,\F_2)=\Br(F)[2]$ is injective, where $G_F$ is the absolute Galois group of $F$; it maps the cup product of the classes of $u$ and $w$ to the class of the quaternion algebra $(u,w)_F$. By Merkurjev's theorem \cite{Me}, $\Br(F)[2]$ is generated by the classes of quaternion algebras, so that the inflation map is an isomorphism; this will be used only in Lemma~\ref{lem:recognition}.

Suppose now that $G_F(2)$ is a Demushkin group of rank $3$. Then $V$ has $8$ elements, and the cup product yields a pairing
\[ b\colon V\times V\longrightarrow\F_2 \]
with the following properties.
\begin{itemize}[leftmargin=1.3cm]
\item[(P1)] $b$ is symmetric, bilinear and non-degenerate.
\item[(P2)] For $u,w\in F^\times$ the following are equivalent: $b(\cl u,\cl w)=0$; the algebra
$(u,w)_F$ splits; $w=X^2-uY^2$ for some $X,Y\in F$.
\item[(P3)] $b(v,v)=b(v,-1)$ for all $v\in V$.
\item[(P4)] $b(\cl u,\cl{1-u})=0$ for all $u\in F$, $u\neq0,1$.
\end{itemize}
Indeed, (P1) is the definition of a Demushkin group, (P2) is the norm criterion for quaternion algebras, and (P3), (P4) hold because $(u,-u)_F$ and $(u,1-u)_F$ split; see \cite[Ch.~III]{Lam}. For $v\in V$ we put
\[ N(v)=\{w\in V: b(v,w)=0\}, \]
and $N(u)=N(\cl u)$ for $u\in F^\times$. By (P2), $N(u)$ is the image in $V$ of the group of non-zero norms from $F(\sqrt u)$, and by (P1) it has $4$ elements if $\cl u\neq1$. We also note that $F$ is infinite, since a finite field has only two square classes.

\subsection{The invariant $f$ and the square root of $2$}
Let $F$ be a field of characteristic different from $2$ such that $G=G_F(2)$ is a Demushkin group. Then $\chi_G$ is the $2$-adic cyclotomic character, defined by $\sigma(\zeta)=\zeta^{\chi_G(\sigma)}$ for all roots of unity $\zeta$ of $2$-power order. 
Indeed, by Kummer theory $H^1(G,\mu_{2^j})=F^\times/F^{\times2^j}$ maps onto $F^\times/\sq$ for every $j$, so that the cyclotomic character has the property which characterises $\chi_G$; see \cite[\S7]{Ef03} and \cite[\S2.3]{KS}.

\begin{lemma}\label{lem:f2}
Let $F$ be a field with $G_F(2)\cong D_f$. Then $f\geq3$ if and only if $2\in\sq$.
\end{lemma}
\begin{proof}
Let $\zeta_8$ be a primitive $8$-th root of unity in $F(2)$. Then
$\theta=\zeta_8+\zeta_8^{-1}$ satisfies $\theta^2=2$, and for $\sigma\in G_F(2)$ with $u=\chi(\sigma)$ we have $\sigma(\theta)=\zeta_8^{u}+\zeta_8^{-u}$, which equals $\theta$ if $u\equiv\pm1\pmod 8$ and $-\theta$ if $u\equiv\pm3\pmod 8$. So the stabiliser of $\theta$ in $\Z_2^\times$ is
$\{u:\ u\equiv\pm1\ (\mathrm{mod}\ 8)\}=\{\pm1\}(1+8\Z_2)$, and $\theta\in F$ if and only if $\im(\chi)\subseteq\{\pm1\}\times U_3$. By Theorem~\ref{thm:classification} this holds if and only if $f\ge3$.
\end{proof}

Thus the question which of the groups $D_f$ are maximal pro-$2$ Galois groups is a question about a single element of $F$. It is not visible in the pairing $b$: by Lemma~\ref{lem:formula} below, the triple $(V,b,\cl{-1})$ is the same for all $f$.

\section{The pairing on square classes}\label{sec:pairing}
In this section $F$ is a field such that $G_F(2)$ is a Demushkin group of rank $3$, and $V$, $b$ are as in Section~\ref{sec:prelim}. Nothing is assumed about the class of $2$.

\begin{lemma}\label{lem:m1}
$b(-1,-1)=1$. In particular, $-1$ is not a sum of two squares in $F$.
\end{lemma}
\begin{proof}
By (P3) we have $b(v,v)=b(v,-1)$ for all $v\in V$. If $\cl{-1}=1$, then $b$ is alternating and non-degenerate on a space of dimension $3$, which is impossible. 

Now we suppose that $\cl{-1}\ne1$ and $b(-1,-1)=0$. Then $\cl{-1}$ lies in the subspace $N(-1)$, which has dimension $2$; on this subspace $b$ is alternating by (P3), and $\cl{-1}$ is orthogonal to all of it. An alternating form on a plane with a non-trivial radical vanishes, so $b|_{N(-1)}=0$. Hence $N(-1)$ is a totally isotropic subspace of dimension $2$ in a non-degenerate space of dimension $3$, which is again impossible. The last assertion follows from (P2).
\end{proof}

We put
\[ H=N(-1)=\{\cl u:\ u\in F^\times \text{ is a sum of two squares}\}. \]
By Lemma~\ref{lem:m1}, $H$ is a subgroup of order $4$ which does not contain $\cl{-1}$, so that $V=\{\pm1\}\times H$. Every $v\in V$ can be written uniquely as
\[ v=\eps\,g,\qquad \eps\in\{1,-1\},\quad g\in H . \]
We call $\eps=\eps(v)$ the \emph{sign} of $v$ and $g=\kappa(v)$ its \emph{$H$-component}; for $u\in F^\times$ we write $\eps(u)=\eps(\cl u)$ and $\kappa(u)=\kappa(\cl u)$. Thus $\eps(u)=1$ if and only if $u$ is a sum of two squares. Both $\eps$ and $\kappa$ are multiplicative, and $\eps(-u)=-\eps(u)$, $\kappa(-u)=\kappa(u)$. The word ``sign''  is used for convenience only; the field $F$ is not formally real (Proposition~\ref{prop:basic}).

\begin{lemma}\label{lem:formula}
For $\eps,\eps'\in\{1,-1\}$ and $g,g'\in H$,
\[ b(\eps g,\eps'g')=\begin{cases}1&\text{if }\eps=\eps'=-1,\\0&\text{otherwise}\end{cases}
\;+\;\begin{cases}1&\text{if }g\ne1,\ g'\neq1\text{ and }g\neq g',\\0&\text{otherwise.}\end{cases} \]
\end{lemma}
\begin{proof} 
We have $b(-1,-1)=1$ and $b(-1,g)=0$ for $g\in H$. In particular, $b(\eps,\eps')=1$ if and only if $\eps=\eps'=-1$.

By (P3), $b(g,g)=b(g,-1)=0$ for $g\in H$, so that $b$ is alternating on $H$. Since $V$ is the orthogonal sum of $\{\pm 1\}$ and $H$ and $b$ is non-degenerate, $b|_H$ is non-degenerate; in particular $b|_H\not=0$. Hence there are two distinct non-trivial elements $a,c\in H$ such that $b(a,c)=1$. We have $H=\{1,a,c,ac\}$ and $b(a,ac)=b(c,ac)=1$. Thus $b(g,g')=1$ if and only if 1, $g$ and $g'$ are all different. 

Thus
\[
\begin{aligned}
 b(\eps g,\eps'g') &=b(\eps,\eps')+ b(\eps, g') + b(g,\eps ') +b(g,g')=b(\eps,\eps') +b(g,g')\\
 &=\begin{cases}1&\text{if }\eps=\eps'=-1,\\0&\text{otherwise}\end{cases}
\;+\;\begin{cases}1&\text{if }g\ne1,\ g'\neq1\text{ and }g\neq g',\\0&\text{otherwise,}\end{cases}
 \end{aligned}
 \]
as desired.
\end{proof}

In what follows we fix two distinct non-trivial elements $a,c$ of $H$, so that
$H=\{1,a,c,ac\}$. Table~\ref{tab:N} lists the groups $N(v)$ given by Lemma~\ref{lem:formula}.
\begin{table}[H]
\centering
\setlength{\tabcolsep}{8pt}
\renewcommand{\arraystretch}{1.1}
\begin{tabular}{|c | c| @{}c |c |}
\hline
$v$ & $N(v)$ & $v$ & $N(v)$\\\hline
$-1$ & $\{1,\ a,\ c,\ ac\}$ & & \\
$a$ & $\{1,\ -1,\ a,\ -a\}$ & $-a$ & $\{1,\ a,\ -c,\ -ac\}$\\
$c$ & $\{1,\ -1,\ c,\ -c\}$ & $-c$ & $\{1,\ c,\ -a,\ -ac\}$\\
$ac$ & $\{1,\ -1,\ ac,\ -ac\}$ & $-ac$ & $\{1,\ ac,\ -a,\ -c\}$\\
\hline
\end{tabular}
\caption{The groups $N(v)$ for $v\ne1$.}\label{tab:N}
\end{table}

The Steinberg relation (P4) now takes the following form.

\begin{lemma}\label{lem:tri}
Let $X,Y,Z\in F^\times$ with $X+Y+Z=0$. Then
\[ \eps(X)=\eps(Y)=\eps(Z)\quad\Longleftrightarrow\quad \kappa(X),\ \kappa(Y),\ \kappa(Z)\ \text{are pairwise distinct.} \]
\end{lemma}
\begin{proof}
Put $u=-X/Z$. Then $1-u=-Y/Z$, and (P4) gives $b(\cl{-XZ},\cl{-YZ})=0$. The class $\cl{-XZ}$ has sign $-\eps(X)\eps(Z)$ and $H$-component $\kappa(X)\kappa(Z)$, and similarly for $\cl{-YZ}$. In the formula of Lemma~\ref{lem:formula}, the first summand equals $1$ if and only if
$\eps(X)=\eps(Z)$ and $\eps(Y)=\eps(Z)$; the second summand equals $1$ if and only if
$\kappa(X)\kappa(Z)\ne1$, $\kappa(Y)\kappa(Z)\neq1$ and $\kappa(X)\kappa(Z)\ne \kappa(Y)\kappa(Z)$, that is, if and only if
$\kappa(X),\kappa(Y),\kappa(Z)$ are pairwise distinct. Since the sum is $0$ (in $\F_2$), the two summands are equal.
\end{proof}

We shall use Lemma~\ref{lem:tri} in the following way. Suppose that
\( T=T_1+T_2 \)
with $T,T_1,T_2\in F^\times$, and that the classes of $T_1$ and $T_2$ are known. Applying the
lemma to $T_1+T_2+(-T)=0$ one finds the following restrictions on the class of $T$:
\begin{equation}\label{eq:reading}
\begin{array}{ll}
\eps(T_1)\ne\eps(T_2),\ \kappa(T_1)\neq \kappa(T_2): & \kappa(T)\in\{\kappa(T_1),\kappa(T_2)\};\\[2pt]
\eps(T_1)=\eps(T_2)=\eps,\ \kappa(T_1)\neq \kappa(T_2): & \text{either }\eps(T)=\eps,\ \kappa(T)\in\{\kappa(T_1),\kappa(T_2)\},\\
 & \text{or }\eps(T)=-\eps,\ \kappa(T)\notin\{\kappa(T_1),\kappa(T_2)\};\\[2pt]
\eps(T_1)=\eps(T_2)=\eps,\ \kappa(T_1)=\kappa(T_2): & \eps(T)=\eps.
\end{array}
\end{equation}
In each of these cases exactly four classes remain. 
If $\eps(T_1)\ne\eps(T_2)$ and $\kappa(T_1)=\kappa(T_2)$, there is no restriction.

The rules \eqref{eq:reading} can also be written as one linear equation for the class of $T$. Apply (P4) to $T_1/T$; then $1-T_1/T=T_2/T$, and $b(\cl{T_1T},\cl{T_2T})=0$. Expanding by bilinearity and using (P3) $b(\cl T,\cl T)=b(\cl T,-1)$, we obtain
\begin{equation}\label{eq:linear}
b\bigl(\cl T,\ \cl{-T_1T_2}\bigr)=b\bigl(\cl{T_1},\cl{T_2}\bigr).
\end{equation}
So every relation $T=T_1+T_2$ gives one affine linear equation over $\F_2$ for $\cl T$. Three such equations with linearly independent vectors $\cl{-T_1T_2}$ determine $\cl T$, and a relation among these vectors which is not respected by the right-hand sides is a contradiction.

\begin{lemma}\label{lem:exist}
Let $p,q\in V$ with $b(-p,q)=0$, $q\ne1$ and $q\neq p$. Then there are infinitely many
$x\in F$ such that
\[ \cl x=p\qquad\text{and}\qquad\cl{1+x}=q . \]
\end{lemma}
\begin{proof}
Choose $p_0,q_0\in F^\times$ with $\cl{p_0}=p$ and $\cl{q_0}=q$. By (P2) the conic $q_0Z^2=X^2+p_0Y^2$ has an $F$-rational point. Since  $F$ is infinite,  it has infinitely many $F$-rational points. 
A point with $Z=0$ exists only if $-p_0$ is a square, and then there are two of them. A point with $X=0$ would give $q=p$, and a point with $Y=0$ would
give $q=1$. Hence all but at most two rational points satisfy $XYZ\ne0$. For such a point put $x=p_0Y^2/X^2$; then $\cl x=p$ and $1+x=q_0Z^2/X^2$ has class $q$. Each $x$ arises from at
most four points.
\end{proof}

The Steinberg relation says that the classes of $-x$ and $1+x$ are orthogonal for every $x$.
Lemma~\ref{lem:exist} is the converse: every orthogonal pair $(p,q)$ with $q\ne1$ and $q\ne p$ is realised. The relation (P4) holds in all fields, and also for the pairings of Remarks~\ref{rem:twokinds} and~\ref{rem:imit}. Lemma~\ref{lem:exist} uses (P2): the vanishing of $b$ produces elements  of $F$. This fails for those pairings, and the proof of Theorem~\ref{thm:A} has to use it.

\begin{remark}\label{rem:MMS}
Let $S\subseteq F^\times$ be the subgroup of the elements whose class lies in $\{\pm1\}$. Following \cite{MMS04}, $F$ is called \emph{$S$-rigid} if $S+aS\subseteq S\cup aS$ for every $a\notin S\cup-S$. By \eqref{eq:reading}, $F$ behaves like an $S$-rigid field on pairs of opposite signs: if $\eps(T_1)\neq\eps(T_2)$ and $\kappa(T_1)\neq\kappa(T_2)$, then
$\kappa(T_1+T_2)\in\{\kappa(T_1),\kappa(T_2)\}$. But $F$ is not $S$-rigid. Let $g\neq g'$ be non-trivial elements of $H$. By Lemma~\ref{lem:exist} there is $x$ with $\cl x=g$ and $\cl{1+x}=-g'$, and then $1+x\in S+xS$, while $1+x\notin S\cup xS$. These are the elements of
Definition~\ref{def:type} below. The additive structure of multiplicative subgroups containing the squares, and its relation with small Galois groups, is studied in \cite{MMS04}.
\end{remark}

\section{Proof of Theorem \ref{thm:A}}\label{sec:proof}
Let $F$ be a field such that $G_F(2)$ is a Demushkin group of rank $3$. We keep the notation of
Section~\ref{sec:pairing}; in particular $H=\{1,a,c,ac\}$. We assume that
\[ \cl2=1 \]
and derive a contradiction. Under this assumption, multiplication by $2$ does not change
the class of an element.

\begin{definition}\label{def:type}
Let $g\neq g'$ be non-trivial elements of $H$. An element $x\in F^\times$ is \emph{of type
$(g;g')$} if
\[ \cl x=g\qquad\text{and}\qquad\cl{1+x}=-g' . \]
\end{definition}
Thus $x$ is a sum of two squares, $1+x$ is not, and the $H$-components of $1$, $x$, $1+x$ are
pairwise distinct. Since $b(-g,-g')=1+1=0$ by Lemma~\ref{lem:formula}, Lemma~\ref{lem:exist}
shows that there are infinitely many elements of each type.

\begin{lemma}\label{lem:dich}
Let $x$ be an element of type $(c;a)$. Then $\cl{x-1}=-1$ or $\cl{x-1}=c$.
\end{lemma}
\begin{proof}
Note that $x\ne1$. We apply \eqref{eq:reading} twice. 

In $x-1=x+(-1)$, the two terms have classes
$c$ and $-1$: opposite signs and distinct $H$-components, so $\kappa(x-1)\in\{1,c\}$. Hence $[x-1]\in \{1,-1, c, -c\}$.

In
$x-1=(x+1)+(-2)$, the two terms have classes $-a$ and $-1$, since $\cl2=1$: equal signs and
distinct $H$-components, so either $\eps(x-1)=-1$ and $\kappa(x-1)\in\{1,a\}$, or $\eps(x-1)=1$ and
$\kappa(x-1)\in\{c,ac\}$. Hence $[x-1]\in \{ -1,-a,c,ac\}$. 

The two conditions together imply $[x-1]\in \{1,-1, c, -c\} \cap  \{ -1,-a,c,ac\} = \{-1,c\}$.
\end{proof}

\begin{lemma}\label{lem:inv}
Let $x$ be an element of type $(c;a)$ with $\cl{x-1}=-1$. Then $x'=1/x$ is an element of type
$(c;ac)$ with $\cl{x'-1}=c$.
\end{lemma}
\begin{proof}
We have $\cl{x'}=c$, $\cl{x'+1}=\cl{(x+1)/x}=(-a)c=-ac$ and
$\cl{x'-1}=\cl{-(x-1)/x}=(-1)(-1)c=c$.
\end{proof}

\begin{lemma}\label{lem:circle}
For every non-trivial $g\in H$ there exists $h\in F$, $h\notin\{0,1,-1\}$, such that
\[ \cl{1+h}=\cl{1-h}=g\qquad\text{and}\qquad\cl h\in\{1,g\}. \]
\end{lemma}
\begin{proof}
Write $g=\cl{X^2+Y^2}$ with $X,Y\in F$. Since $g\ne1$, both $X$ and $Y$ are non-zero. Put $t=Y/X$, so that $\cl{1+t^2}=g$, and
\[ h=\frac{1-t^2}{1+t^2},\qquad\text{so that}\qquad 1+h=\frac{2}{1+t^2},\quad 1-h=\frac{2t^2}{1+t^2}. \]
As $\cl2=1$, we get $\cl{1+h}=\cl{1-h}=g$. Clearly $h\ne\pm1$, and $h\ne0$ because $t^2=1$ would give $g=\cl2=1$. In $h=1+(-(1-h))$ the two terms have classes $1$ and $-g$, so $\kappa(h)\in\{1,g\}$ by \eqref{eq:reading}. Finally, the element $-h$ has the same properties as $h$, so we may assume that $\eps(h)=1$ and hence $[h]\in \{1,g\}$.
\end{proof}

\begin{lemma}\label{lem:key}
There is no $x\in F$ such that
\[ \cl{x-1}=c,\qquad\cl x=c,\qquad\cl{x+1}=-a . \]
\end{lemma}
\begin{proof}
Suppose that such an $x$ exists. Let $h$ be as in Lemma~\textup{\ref{lem:circle}} for $g=a$. 
Since $\cl h\in\{1,a\}$, the classes of $\pm h^{\pm1}$ lie in
$\{\pm1,\pm a\}$, while $\cl x=c$; so $x\pm h$ and $x\pm h^{-1}$ are non-zero. 
All  elements occurring below are  non-zero.

\medskip
\noindent {\bf Case I: $\cl h=a$.} We apply \eqref{eq:reading} three times.

In $x-h=(x+ 1)+(-(h+1))$, the two terms have classes
$-a$ and $-a$: the same signs and the same $H$-components, so $\eps(x-h)=-1$. 

In $x-h=(x- 1)+(1-h)$, the two terms have classes
$c$ and $a$: the same signs and distinct $H$-components, and $\eps(x-h)=-1$, so $\kappa(x-h)\not\in\{a,c\}$. Hence $\kappa(x-h)\in \{1,ac\}$.

In $x-h=(x)+(-h)$, the two terms have classes
$c$ and $-a$: opposite signs and distinct $H$-components, so $\kappa(x-h)\in\{a,c\}$. This contradicts the fact $\kappa(x-h)\in \{1,ac\}$.

\medskip
\noindent {\bf Case II:  $\cl h=1$.} 

Each row of Table~\ref{tab:caseI} consists of a relation
$T=T_1+T_2$, of the classes of $T_1$ and $T_2$, and of the four classes which
\eqref{eq:reading} leaves for $T$. 
The table has three consecutive rows for each of $x-k$, $x+k$, $x+h$; the class of the element is the intersection of the three sets. Put $k=1/h$. From $\cl h=1$ and $\cl{1+h}=\cl{1-h}=a$ we obtain
\begin{equation}\label{eq:k}
\begin{gathered}
\cl{h-1}=-a,\qquad\cl k=\cl{2k}=1,\qquad \cl{k+1}=\Bigl[\frac{1+h}{h}\Bigr]=a,\\
\cl{k-1}=\Bigl[\frac{1-h}{h}\Bigr]=a,\qquad\cl{k-h}=\Bigl[\frac{(1-h)(1+h)}{h}\Bigr]=1 .
\end{gathered}
\end{equation}
The first nine rows of Table~\ref{tab:caseI} determine the classes of $x-k$, $x+k$ and $x+h$. The last row shows that the relation $x+k=(x+h)+(k-h)$ is incompatible with them.

\begin{table}[H]
\centering
\setlength{\tabcolsep}{6pt}
\renewcommand{\arraystretch}{1.1}
\begin{tabular}{|l|c|c|}
\hline
relation $T=T_1+T_2$
& $[T_1],\ [T_2]$ & classes possible for $T$\\
\hline
$x-k=(x+1)-(k+1)$
& $-a,\ -a$ & $\{-1,\ -a,\ -c,\ -ac\}$\\
$x-k=(x)-k$
& $c,\ -1$ & $\{1,\ c,\ -1,\ -c\}$\\
$x-k=(x-1)-(k-1)$
& $c,\ -a$ & $\{a,\ c,\ -a,\ -c\}$\\
\cline{2-3}
& \multicolumn{2}{r|}{hence $[x-k]=-c$}\\
\hline
$x+k=(x-k)+2k$
& $-c,\ 1$ & $\{1,\ c,\ -1,\ -c\}$\\
$x+k=(x)+k$
& $c,\ 1$ & $\{1,\ c,\ -a,\ -ac\}$\\
$x+k=(x-1)+(k+1)$
& $c,\ a$ & $\{a,\ c,\ -1,\ -ac\}$\\
\cline{2-3}
& \multicolumn{2}{r|}{hence $[x+k]=c$}\\
\hline
$x+h=(x+1)+(h-1)$
& $-a,\ -a$ & $\{-1,\ -a,\ -c,\ -ac\}$\\
$x+h=(x-1)+(h+1)$
& $c,\ a$ & $\{a,\ c,\ -1,\ -ac\}$\\
$x+h=(x)+h$
& $c,\ 1$ & $\{1,\ c,\ -a,\ -ac\}$\\
\cline{2-3}
& \multicolumn{2}{r|}{hence $[x+h]=-ac$}\\
\hline
$x+k=(x+h)+(k-h)$
& $-ac,\ 1$ & $\{1,\ ac,\ -1,\ -ac\}$\\
\cline{2-3}
& \multicolumn{2}{r|}{contradicting $[x+k]=c$}\\
\hline
\end{tabular}
\caption{The case $\cl h=1$ of Lemma~\ref{lem:key}; here $k=1/h$.}\label{tab:caseI}
\end{table}

In both cases we have reached a contradiction.
\end{proof}

\begin{proof}[Proof of Theorem~\textup{\ref{thm:A}}]
A field of characteristic $2$ has a free group $G_F(2)$, so we may assume $\chr F\ne2$. Suppose that
$\cl 2=1$. 
By Lemma~\ref{lem:exist} there is an element $x\in F$ of type $(c;a)$. By
Lemma~\ref{lem:dich}, $\cl{x-1}=c$ or $\cl{x-1}=-1$. In the first case $x$ contradicts Lemma~\ref{lem:key}. In the second case $x'=1/x$ is of type $(c;ac)$ with $\cl{x'-1}=c$ by Lemma~\ref{lem:inv}. 
Now Lemma~\ref{lem:key} holds for any two distinct non-trivial elements of $H$ in place of $c$ and $a$; applied to $c$, $ac$ it is contradicted by $x'$. Hence $\cl2\ne1$.
\end{proof}

\begin{remark}\label{rem:where2}
The hypothesis $\cl2=1$ is used in Lemma~\ref{lem:dich}, in the construction of $h$, and in
\eqref{eq:k} for the class of $2k$. In the field $\Q_2$, where $H$ consists of the classes of
$1,2,5,10$, the element $x=2$ is of type $(2;5)$, because $3\sim-5$. There $\cl{x-1}=1$,
which is not one of the two classes of Lemma~\ref{lem:dich}.
\end{remark}

\section{The classification and first consequences}\label{sec:cons}

\subsection{Proof of Theorem \ref{thm:B}}
Let $F$ be a field such that $G_F(2)$ is a Demushkin group of rank $3$. Then $\chr F\ne2$, and by Theorem~\ref{thm:classification} we have $G_F(2)\cong D_f$ for a unique $f$. By Theorem~\ref{thm:A}, $2$ is not a square in $F$, so $f=2$ by Lemma~\ref{lem:f2}. Hence $G_F(2)\cong D_2\cong G_{\Q_2}(2)$. If $G_F(2)\cong D_f$ for some field $F$ and some $f$, the same argument gives $f=2$; so $D_f$ is not a maximal pro-$2$ Galois group for $3\le f\le\infty$.\qed

\begin{corollary}\label{cor:roots}
Let $F$ be a field such that $G_F(2)$ is a Demushkin group of rank $3$.
\begin{enumerate}[label=\textup{(\alph*)}]
\item The classes of $-1$, $2$ and $-2$ are three distinct non-trivial elements of $V$; $2$ is a sum of two squares in $F$, and $-1$, $-2$ are not.
\item The cyclotomic character $G_F(2)\to\Z_2^\times$ is surjective; that is,
$\Gal(F(\mu_{2^\infty})/F)\cong\Z_2^\times$.
\item $G_F(2)^{\mathrm{ab}}\cong\Z/2\times\Z_2^2$, and the torsion subgroup of $G_{F(\sqrt{-1})}(2)^{\mathrm{ab}}$ is cyclic of order $4$.
\end{enumerate}
\end{corollary}
\begin{proof}
(a) By Lemma~\ref{lem:m1}, $\eps(-1)=-1$, while $\eps(2)=1$ because $2=1+1$. By Theorem~\ref{thm:A}, $\cl2\neq1$. 

(b) The image is $\{\pm1\}\times U_2=\Z_2^\times$. 

(c) The first assertion is read off from the relation $x^2y^4[y,z]=1$. The group $G_{F(\sqrt{-1})}(2)$ is a Demushkin group of rank $4$ whose character has image $U_2=1+4\Z_2$; for such a group $G$ one has $G^{\mathrm{ab}}\cong\Z/4\times\Z_2^3$ \cite{La}.
\end{proof}

Part (c) shows where the invariant $f$ is hidden: the abelianisation of $D_f$ is $\Z/2\times\Z_2^2$ for every $f$, whereas the abelianisation of the subgroup of index $2$ which is the kernel of $\chi$ modulo $4$ has torsion subgroup of order $2^f$, and is torsion-free for $f=\infty$. These are statements about the abstract groups $D_f$; what distinguishes them in a field is how the group is attached to the arithmetic of $F$, through the cyclotomic character.

\subsection{Characteristic, orderings, Witt ring}
The statements of the next proposition do not depend on Theorem~\ref{thm:A}; they hold for any field $F$ with $G_F(2)\cong D_f$, whatever $f$ is.

\begin{proposition}\label{prop:basic}
Let $F$ be a field such that $G_F(2)$ is a Demushkin group of rank $3$.
\begin{enumerate}[label=\textup{(\alph*)}]
\item $F$ has characteristic $0$.
\item $F$ is not formally real.
\item The Witt ring $W(F)$ is isomorphic to $W(\Q_2)$. In particular $F$ has level $4$, and every quadratic form of dimension $5$ over $F$ is isotropic.
\end{enumerate}
\end{proposition}
\begin{proof}
(a) We know that $\chr F\ne2$. In a field of odd characteristic $-1$ is a sum of two squares, already in the prime field; this is excluded by Lemma~\ref{lem:m1}.

(b) Suppose that $F$ has an ordering, and let $R$ be a real closure of $F$ inside an algebraic closure containing $F(2)$. The non-trivial automorphism of $R(\sqrt{-1})$ over $R$ restricts to an element of $G_F(2)$ of order $2$, since it moves $\sqrt{-1}\in F(2)$. But $G_F(2)$ is torsion-free.

(c) The field $\Q_2$ is a field of the kind considered, by \eqref{eq:Q2}. By
Lemma~\ref{lem:formula}, applied to $F$ and to $\Q_2$, there is an isomorphism $t\colon V_F\to V_{\Q_2}$ with $t(\cl{-1})=\cl{-1}$ which is compatible with the pairings. 
By (P2) this means that $w$ is represented by the form $\langle1,-u\rangle$ over $F$ if and only if $t(\cl w)$ is represented by $\langle1,-t(\cl u)\rangle$ over $\Q_2$. 
By Harrison's criterion \cite[Ch.~XII, \S1]{Lam}, $t$ induces an isomorphism $W(F)\cong W(\Q_2)$ which preserves dimensions and isotropy of forms. The level of $\Q_2$ is $4$ and its $u$-invariant is $4$.
\end{proof}

The following converse is a consequence of Merkurjev's theorem.

\begin{lemma}\label{lem:recognition}
Let $F$ be a field of characteristic different from $2$ with $|F^\times/\sq|=8$. For $v=\cl u$, $v'=\cl w$ in $V$ put $\beta(v,v')=0$ if the quaternion algebra $(u,w)_F$ splits, and $\beta(v,v')=1$ otherwise. If $\beta\colon V\times V\to\F_2$ is bilinear and non-degenerate, then $G_F(2)$ is a Demushkin group of rank $3$.
\end{lemma}
\begin{proof}
Let $(u,w)_F$ and $(u',w')_F$ be two non-split quaternion algebras. The linear forms $\beta(\cl u,\cdot)$ and $\beta(\cl{u'},\cdot)$ on $V$ are non-zero, hence equal or linearly independent; in both cases there is $z\in F^\times$ with $\beta(\cl u,\cl z)=\beta(\cl{u'},\cl z)=1$.
If two non-split quaternion algebras have a common slot, say $(u,w)_F$ and $(u,z)_F$, then they are isomorphic, because the class of $(u,w)_F\otimes(u,z)_F$ in $\Br(F)$ is that of $(u,wz)_F$, which splits as $\beta(\cl u,\cl{wz})=1+1=0$.
Hence $(u,w)_F\cong(u,z)_F\cong(u',z)_F\cong(u',w')_F$. Thus the classes of quaternion algebras form a subgroup of order $2$ of $\Br(F)$, which is all of $\Br(F)[2]$ by Merkurjev's theorem \cite{Me}. 
By Section~\ref{sec:prelim}, $H^2(G_F(2),\F_2)$ has order $2$ and the cup product on $H^1(G_F(2),\F_2)=V$ is $\beta$. So $G_F(2)$ is a Demushkin group of rank $3$.
\end{proof}

\begin{proof}[Proof of the equivalence of \textup{(i)}, \textup{(ii)} and \textup{(iii)} in Theorem~\textup{\ref{thm:C}}]
(i)$\Rightarrow$(ii) is Theorem~\ref{thm:B}, and (ii)$\Rightarrow$(i) is \eqref{eq:Q2}.
(i)$\Rightarrow$(iii) is Proposition~\ref{prop:basic}(c). 
For (iii)$\Rightarrow$(i), let $W(F)\cong W(\Q_2)$. By Harrison's criterion \cite[Ch.~XII, \S1]{Lam} there is an isomorphism $t\colon V_F\to V_{\Q_2}$ such that $(u,w)_F$ splits if and only if the quaternion algebra over $\Q_2$
with slots in the classes $t(\cl u)$, $t(\cl w)$ splits. Hence $|V_F|=8$, and the function $\beta$ of Lemma~\ref{lem:recognition} is the Hilbert symbol of $\Q_2$ transported by $t$; it is bilinear and non-degenerate. Now apply Lemma~\ref{lem:recognition}.
\end{proof}

Thus the Witt ring recognises the Demushkin fields of rank $3$, but it does not distinguish between the groups $D_f$. That only $D_2$ occurs is the content of Theorem~\ref{thm:A}.

\subsection{$W$-groups}
For a field $F$ of characteristic different from $2$ let $F^{(3)}$ be the compositum of all Galois extensions of $F$ with group $\Z/2$, $\Z/4$ or the dihedral group of order $8$. The group $\mathcal G_F=\Gal(F^{(3)}/F)$ is the \emph{$W$-group} of $F$ \cite{MS90,MS96}. It is the quotient of $G_F(2)$ by the third term $G^{(3)}=(G^{(2)})^2[G^{(2)},G]$ of its descending $2$-central series, where $G^{(2)}=G^2[G,G]$. For $F=\Q_2$ it has order $2^8$.

\begin{proof}[Proof of Corollary~\textup{\ref{cor:W}}]
Let $\mathcal G_F\cong\mathcal G_{\Q_2}$. A quadratic extension $F(\sqrt u)$ embeds into a cyclic extension of degree $4$ of $F$ if and only if $u$ is a sum of two squares; this property is visible in $\mathcal G_F$. Over $\Q_2$ it fails for $u=-1$. Hence the form $\langle1,1\rangle$ is not universal over $F$, and in this situation an isomorphism of $W$-groups implies an isomorphism of Witt rings \cite{MS96}. Thus $W(F)\cong W(\Q_2)$, and
Theorem~\ref{thm:C} applies.
\end{proof}

\begin{remark}\label{rem:416}
Let $F''$ be the maximal $\Z/2$-elementary meta-abelian extension of $F$: one adjoins all square roots of elements of $F$, and then all square roots of elements of the field so obtained. 
Then $F^{(3)}\subseteq F''$, and $\Gal(F''/F)=G/\Phi(\Phi(G))$ for $G=G_F(2)$, where $\Phi$ denotes the Frattini subgroup; so $\Gal(F''/F)$ determines $\mathcal G_F$. 
In \cite[Remark~4.16]{KS} it is stated that the valuation of \cite[Theorem~1]{KS} can be obtained from the hypothesis $\Gal(F''/F)\cong\Gal(\Q_2''/\Q_2)$ alone. Corollary~\ref{cor:W} proves this statement.
We point out that the quotient $D_f/\Phi(\Phi(D_f))$ is the same for all $f$. Indeed, let $P$ be the free pro-$2$ group on $x,y,z$. 
Then $y^{2^f}\in\Phi(\Phi(P))$ for $f\ge2$, so that $D_f/\Phi(\Phi(D_f))$
is the quotient of $P/\Phi(\Phi(P))$ by the normal subgroup generated by the image of $x^2[y,z]$, for every $f$. Hence the information that $2$ is not a square in $F(\sqrt{-1})$, which enters the proof in \cite{KS} through \cite[Lemma~3.4]{KS} and is derived there from the structure of $G_{\Q_2}(2)$, cannot be extracted from $\Gal(F''/F)$ by group theory. It is supplied by Theorem~\ref{thm:A}.
\end{remark}

\subsection{Finite extensions}
\begin{proposition}\label{prop:ext}
Let $F$ be a field such that $G_F(2)$ is a Demushkin group of rank $3$, and let $E$ be a finite extension of $F$ contained in $F(2)$. Then there is an extension $K$ of $\Q_2$ with $[K:\Q_2]=[E:F]$ such that $G_E(2)\cong G_K(2)$. In particular, $G_E(2)$ is a Demushkin group of rank $[E:F]+2$.
\end{proposition}
\begin{proof}
We have $E(2)=F(2)$, so $G_E(2)$ is an open subgroup of index $[E:F]$ of $G_F(2)$. Fix an isomorphism $G_F(2)\cong G_{\Q_2}(2)$ and let $K$ be the fixed field in $\Q_2(2)$ of the image of $G_E(2)$.
\end{proof}

For quadratic extensions one can be explicit. By Theorem~\ref{thm:D}, proved in the next section, every quadratic extension of $F$ is of the form $F(\sqrt d)$ with $d\in\{-1,\pm2,\pm5,\pm10\}$.

\begin{corollary}\label{cor:quadratic}
Let $F$ be as in Proposition~\textup{\ref{prop:ext}} and let $d\in\{-1,\pm2,\pm5,\pm10\}$. Then
\[ G_{F(\sqrt d)}(2)\cong G_{\Q_2(\sqrt d)}(2) . \]
These are the Demushkin groups of rank $4$ given in  Table~\textup{\ref{tab:quad}}.
\end{corollary}
\begin{table}[H]
\centering
\setlength{\tabcolsep}{4pt}
\renewcommand{\arraystretch}{1.1}
\begin{tabular}{|c | l | l|}\hline
$d$ & image of the cyclotomic character of $F(\sqrt d)$ & defining relation of $G_{F(\sqrt d)}(2)$\\\hline
$-1$ & $1+4\Z_2$ & $x_1^4[x_1,x_2][x_3,x_4]=1$\\
$2$ & $\{\pm1\}\times(1+8\Z_2)$ & $x_1^2[x_1,x_2]\,x_3^8[x_3,x_4]=1$\\
$-2$ & $\{u\in\Z_2^\times:\ u\equiv1,3\ (\mathrm{mod}\ 8)\}$ & $x_1^6[x_1,x_2][x_3,x_4]=1$\\
$\pm5,\ \pm10$ & $\Z_2^\times$ & $x_1^2[x_1,x_2]\,x_3^4[x_3,x_4]=1$\\
\hline
\end{tabular}
\caption{The maximal pro-$2$ Galois groups of the quadratic extensions of $F$.}\label{tab:quad}
\end{table}
\begin{proof}
The group $G_{F(\sqrt d)}(2)$ is a Demushkin group of rank $4$, and its character is the cyclotomic character of $F(\sqrt d)$, whose image is the subgroup of $\Z_2^\times$ fixing $F(\sqrt d)\cap F(\mu_{2^\infty})$. 
By Corollary~\ref{cor:roots}, $F(\mu_8)=F(\sqrt{-1},\sqrt2)$ has degree $4$ over $F$. 
Every quadratic subextension of $F(\mu_{2^\infty})/F$ lies in $F(\mu_8)$, because the squares in $\Z_2^\times$ form the subgroup $1+8\Z_2$. 
The quadratic subextensions of $F(\mu_8)/F$ are $F(\sqrt{-1})$, $F(\sqrt2)$ and $F(\sqrt{-2})$, the fixed fields of the subgroups of $\Z_2^\times$ listed in the first three rows; and $F(\sqrt d)\cap F(\mu_{2^\infty})=F$ for the remaining $d$. The same holds over $\Q_2$. 
A Demushkin group is determined by its rank and the image of its character, and the relations are those of \cite{La}.
\end{proof}

\section{Square classes of rational numbers}\label{sec:rational}
In this section we prove Theorem~\ref{thm:D}. Let $F$ be a field such that $G_F(2)$ is a Demushkin group of rank $3$. By Proposition~\ref{prop:basic}, $\Q\subseteq F$. By Corollary~\ref{cor:roots}, the class of $2$ is a non-trivial element of $H$. From now on
\[ c=\cl2 , \]
and $a$ denotes one of the two elements of $H\setminus\{1,c\}$; the other one is $ac$. We use the notation of Section~\ref{sec:pairing}, and in particular the rules \eqref{eq:reading}.

\begin{lemma}\label{lem:small}
\begin{enumerate}[label=\textup{(\roman*)}]
\item $\cl3\in\{1,\ c,\ -a,\ -ac\}$.
\item If $\cl3=-a$, then $\cl5\in\{a,\ c\}$.
\item If $\cl3=-a$ and $\cl5=a$, then $\cl7=-1$.
\end{enumerate}
\end{lemma}
\begin{proof}
(i) Apply \eqref{eq:reading} to $3=1+2$; the terms have classes $1$ and $c$.
(ii) In $5=1+4$ both terms have class $1$, so $\eps(5)=1$. In $5=2+3$ the terms have classes $c$ and $-a$, so $\kappa(5)\in\{c,a\}$.
(iii) The relations $7=8+(-1)$ and $7=4+3$, with terms of classes $c,-1$ and $1,-a$, give $\kappa(7)\in\{c,1\}\cap\{1,a\}=\{1\}$. In $7=5+2$ the terms have classes $a$ and $c$, so either $\eps(7)=1$ and $\kappa(7)\in\{a,c\}$, or $\eps(7)=-1$. Hence $\cl7=-1$.
\end{proof}

Thus the arithmetic of small integers leaves three possibilities besides the one which occurs in $\Q_2$: $\cl3=1$; $\cl3=c$; and $\cl3\in\{-a,-ac\}$ with $\cl5=c$. We show that they do not occur. The first two are treated together.

\begin{lemma}\label{lem:good}
Assume that $\cl3\in\{1,c\}$. Let $z\in F$ be such that
\[ \bigl(\cl z,\cl{1+z}\bigr)=(a,\,-c)\qquad\text{or}\qquad\bigl(\cl z,\cl{1+z}\bigr)=(-ac,\,-1). \]
Then $\cl{z-1}=-1$.
\end{lemma}
\begin{proof}
The elements $z-1$, $z-2$, $z-3$ are non-zero, since the classes of $1,2,3$ lie in $\{1,c\}$ and the class of $z$ does not. Tables~\ref{tab:pair1} and~\ref{tab:pairc} treat the cases $\cl3=1$ and $\cl3=c$. They are to be read as the tables of Section~\ref{sec:proof}, the middle columns referring to $z$ with $(\cl z,\cl{1+z})=(a,-c)$ and the right-hand columns to $z$ with $(\cl z,\cl{1+z})=(-ac,-1)$. In both tables the first two rows leave two classes for $z-1$, and the assumption that $\cl{z-1}\ne-1$ leads to a contradiction.
\end{proof}

\begin{table}[H]
\centering
\setlength{\tabcolsep}{6pt}
\renewcommand{\arraystretch}{1.1}
\begin{tabular}{|l|c|c|c|c|}
\hline
& \multicolumn{2}{c|}{$([z],[1+z])=(a,-c)$}
& \multicolumn{2}{c|}{$([z],[1+z])=(-ac,-1)$}\\
\cline{2-5}
relation $T=T_1+T_2$
& $[T_1],[T_2]$ & possible for $T$
& $[T_1],[T_2]$ & possible for $T$\\
\hline
$z-1=(z)-1$
& $a,\ -1$ & $\{1,a,-1,-a\}$
& $-ac,\ -1$ & $\{a,c,-1,-ac\}$\\
$z-1=(z+1)-2$
& $-c,\ -c$ & $\{-1,-a,-c,-ac\}$
& $-1,\ -c$ & $\{a,ac,-1,-c\}$\\
\cline{2-5}
\hfill hence $[z-1]$
& \multicolumn{2}{c|}{$\in\{-1,-a\}$}
& \multicolumn{2}{c|}{$\in\{a,-1\}$}\\
\hline
Suppose $[z-1]=$
& \multicolumn{2}{c|}{$-a$}
& \multicolumn{2}{c|}{$a$}\\
\cline{2-5}
$z-2=(z-1)-1$
& $-a,\ -1$ & $\{c,ac,-1,-a\}$
& $a,\ -1$ & $\{1,a,-1,-a\}$\\
$z-2=3z-2(z+1)$
& $a,\ 1$ & $\{1,a,-c,-ac\}$
& $-ac,\ c$ & $\{c,ac,-c,-ac\}$\\
\cline{2-5}
\hfill hence $[z-2]$
& \multicolumn{2}{c|}{impossible}
& \multicolumn{2}{c|}{impossible}\\
\hline
\end{tabular}
\caption{Lemma~\ref{lem:good} in the case $\cl3=1$.}\label{tab:pair1}
\end{table}

\begin{table}[H]
\centering
\setlength{\tabcolsep}{6pt}
\renewcommand{\arraystretch}{1.1}
\begin{tabular}{|l|c|c|c|c|}
\hline
& \multicolumn{2}{c|}{$([z],[1+z])=(a,-c)$}
& \multicolumn{2}{c|}{$([z],[1+z])=(-ac,-1)$}\\
\cline{2-5}
relation $T=T_1+T_2$
& $[T_1],[T_2]$ & possible for $T$
& $[T_1],[T_2]$ & possible for $T$\\
\hline
$z-1=(z)-1$
& $a,\ -1$ & $\{1,a,-1,-a\}$
& $-ac,\ -1$ & $\{a,c,-1,-ac\}$\\
$z-1=(z+1)-2$
& $-c,\ -c$ & $\{-1,-a,-c,-ac\}$
& $-1,\ -c$ & $\{a,ac,-1,-c\}$\\
\cline{2-5}
\hfill hence $[z-1]$
& \multicolumn{2}{c|}{$\in\{-1,-a\}$}
& \multicolumn{2}{c|}{$\in\{a,-1\}$}\\
\hline
Suppose $[z-1]=$
& \multicolumn{2}{c|}{$-a$}
& \multicolumn{2}{c|}{$a$}\\
\cline{2-5}
$z-2=(z-1)-1$
& $-a,\ -1$ & $\{c,ac,-1,-a\}$
& $a,\ -1$ & $\{1,a,-1,-a\}$\\
$z-2=(z)-2$
& $a,\ -c$ & $\{a,c,-a,-c\}$
& $-ac,\ -c$ & $\{1,a,-c,-ac\}$\\
$z-2=(z+1)-3$
& $-c,\ -c$ & $\{-1,-a,-c,-ac\}$
& $-1,\ -c$ & $\{a,ac,-1,-c\}$\\
\cline{2-5}
\hfill hence $[z-2]$
& \multicolumn{2}{c|}{$=-a$}
& \multicolumn{2}{c|}{$=a$}\\
\hline
$z-3=(z-2)-1$
& $-a,\ -1$ & $\{c,ac,-1,-a\}$
& $a,\ -1$ & $\{1,a,-1,-a\}$\\
$z-3=4z-3(z+1)$
& $a,\ 1$ & $\{1,a,-c,-ac\}$
& $-ac,\ c$ & $\{c,ac,-c,-ac\}$\\
\cline{2-5}
\hfill hence $[z-3]$
& \multicolumn{2}{c|}{impossible}
& \multicolumn{2}{c|}{impossible}\\
\hline
\end{tabular}
\caption{Lemma~\ref{lem:good} in the case $\cl3=c$.}\label{tab:pairc}
\end{table}

\begin{lemma}\label{lem:prod}
There are no elements $x,y\in F$ such that
\[ \cl x=a,\quad\cl{1+x}=-c,\quad\cl{1-x}=1\qquad\text{and}\qquad\cl y=-ac,\quad\cl{1+y}=-1,\quad\cl{1-y}=1 . \]
\end{lemma}
\begin{proof}
Suppose that $x,y$ are such elements. Then $xy\ne1$ because $\cl x\neq\cl y$, and
\[ \cl{xy}=-c,\qquad\cl{y(1+x)}=a,\qquad\cl{y(1-x)}=-ac . \]
The three relations of Table~\ref{tab:prod} leave no class for $1-xy$.
\end{proof}

\begin{table}[H]
\centering
\setlength{\tabcolsep}{6pt}
\renewcommand{\arraystretch}{1.1}
\begin{tabular}{|l|c|c|}
\hline
relation $T=T_1+T_2$
& $[T_1],\ [T_2]$ & classes possible for $T$\\
\hline
$1-xy=(1)-(xy)$
& $1,\ c$ & $\{1,\ c,\ -a,\ -ac\}$\\
$1-xy=(1+y)-y(1+x)$
& $-1,\ -a$ & $\{c,\ ac,\ -1,\ -a\}$\\
$1-xy=(1-y)+y(1-x)$
& $1,\ -ac$ & $\{1,\ ac,\ -1,\ -ac\}$\\
\hline
\multicolumn{3}{|r|}{no class is possible for $1-xy$}\\
\hline
\end{tabular}
\caption{The element $1-xy$ in Lemma~\ref{lem:prod}.}\label{tab:prod}
\end{table}

\begin{proposition}\label{prop:three}
The class of $3$ is neither $1$ nor $c$. Thus by Lemma~\ref{lem:small}\textup{(i)},  $3$ is not a sum of two squares in $F$.
\end{proposition}
\begin{proof}
Suppose that $\cl3\in\{1,c\}$. Since $b(-a,-c)=0$ and $b(ac,-1)=0$ by Lemma~\ref{lem:formula},
Lemma~\ref{lem:exist} provides $x,y\in F$ with $(\cl x,\cl{1+x})=(a,-c)$ and
$(\cl y,\cl{1+y})=(-ac,-1)$. By Lemma~\ref{lem:good}, $\cl{1-x}=\cl{1-y}=1$. This contradicts
Lemma~\ref{lem:prod}.
\end{proof}

By Lemma~\ref{lem:small}(i) and Proposition~\ref{prop:three}, $\cl3\in\{-a,-ac\}$. Since $a$ and $ac$ play symmetric roles, we may and shall assume from now on that
\[ a=\cl{-3}. \]

\begin{proposition}\label{prop:five}
The class of $5$ is not $c$. Thus $10$ is not a square in $F$.
\end{proposition}
\begin{proof}
Suppose that $\cl5=c$. As $b(-1,a)=0$, Lemma~\ref{lem:exist} gives $s\in F$ with $\cl{1+s^2}=a$. Put $x=s^2$. The elements $x-2$, $x+3$, $x+4$ are non-zero because $2$, $-3$ and $-4$ are not squares. By the first two rows of Table~\ref{tab:five}, $\cl{x-2}\in\{1,c\}$; the remaining rows show that both values are impossible.
\end{proof}

\begin{table}[H]
\centering
\setlength{\tabcolsep}{6pt}
\renewcommand{\arraystretch}{1.1}
\begin{tabular}{|l|c|c|}
\hline
relation $T=T_1+T_2$
& $[T_1],\ [T_2]$ & classes possible for $T$\\
\hline
$x-2=(x)-2$
& $1,\ -c$ & $\{1,\ c,\ -1,\ -c\}$\\
$x-2=(x+1)-3$
& $a,\ a$ & $\{1,\ a,\ c,\ ac\}$\\
\cline{2-3}
& \multicolumn{2}{r|}{hence $[x-2]\in\{1,c\}$}\\
\hline
Suppose $[x-2]=1$. & & \\
$x+3=(x+1)+2$
& $a,\ c$ & $\{a,\ c,\ -1,\ -ac\}$\\
$x+3=(x) +3$
& $1,\ -a$ & $\{1,\ a,\ -1,\ -a\}$\\
$x+3=(x-2)+5$
& $1,\ c$ & $\{1,\ c,\ -a,\ -ac\}$\\
\cline{2-3}
& \multicolumn{2}{r|}{no class is possible for $x+3$}\\
\hline
Suppose $[x-2]=c$. & & \\
$x+3=(x+1)+2$
& $a,\ c$ & $\{a,\ c,\ -1,\ -ac\}$\\
$x+3=(x)+3$
& $1,\ -a$ & $\{1,\ a,\ -1,\ -a\}$\\
$x+3=(x-2)+5$
& $c,\ c$ & $\{1,\ a,\ c,\ ac\}$\\
\cline{2-3}
& \multicolumn{2}{r|}{hence $[x+3]=a$}\\
\hline
$x+4=(x+3)+1$
& $a,\ 1$ & $\{1,\ a,\ -c,\ -ac\}$\\
$x+4=3x-2(x-2)$
& $-a,\ -1$ & $\{c,\ ac,\ -1,\ -a\}$\\
\cline{2-3}
& \multicolumn{2}{r|}{no class is possible for $x+4$}\\
\hline
\end{tabular}
\caption{Proposition~\ref{prop:five}: here $\cl x=1$, $\cl{1+x}=a=\cl{-3}$ and $\cl5=c$.}\label{tab:five}
\end{table}

\begin{proposition}\label{prop:ind}
For every odd integer $n\geq1$ the class of $n$ in $V$ is $1$, $-a$, $a$ or $-1$ according as $n\equiv1$, $3$, $5$ or $7\pmod 8$.
\end{proposition}
\begin{proof}
By Lemma~\ref{lem:small} and Propositions~\ref{prop:three} and~\ref{prop:five} we have $\cl3=-a$, $\cl5=a$ and $\cl7=-1$; hence the assertion holds for $n\le9$. Let $n\ge11$ and suppose that it holds for all odd integers smaller than $n$. For $k\in\{2,4,6,8,10\}$ the class of $n-k$ is known, and $\cl2=\cl8=c$, $\cl4=1$, $\cl6=-ac$, $\cl{10}=ac$. For each residue class of $n$ modulo $8$, Table~\ref{tab:ind} lists three of the relations $n=(n-k)+k$ and the classes which \eqref{eq:reading} leaves for $n$. In each row the three sets have exactly one common element, as claimed.
\end{proof}

\begin{table}[H]
\centering \small
\setlength{\tabcolsep}{2pt}
\renewcommand{\arraystretch}{1.1}
\begin{tabular}{|c|l l l|c|}
\hline
$n\bmod 8$
& \multicolumn{3}{c|}{classes possible for $n$
by the relation $n=(n-k)+k$}
& $[n]$\\
\hline
$1$
& $k=2:\ \{1,c,-1,-c\}$
& $k=4:\ \{1,a,-c,-ac\}$
& $k=6:\ \{1,c,-a,-ac\}$
& $1$\\
$3$
& $k=2:\ \{1,c,-a,-ac\}$
& $k=6:\ \{a,ac,-a,-ac\}$
& $k=8:\ \{a,c,-a,-c\}$
& $-a$\\
$5$
& $k=2:\ \{a,c,-a,-c\}$
& $k=4:\ \{1,a,c,ac\}$
& $k=10:\ \{a,ac,-a,-ac\}$
& $a$\\
$7$
& $k=2:\ \{a,c,-1,-ac\}$
& $k=4:\ \{1,a,-1,-a\}$
& $k=6:\ \{1,ac,-1,-ac\}$
& $-1$\\
\hline
\end{tabular}
\caption{The induction step in Proposition~\ref{prop:ind}.}\label{tab:ind}
\end{table}

\begin{proof}[Proof of Theorem~\textup{\ref{thm:D}}]
By Proposition~\ref{prop:ind}, $\cl{-1}$, $\cl2=c$ and $\cl5=a$ have signs $-1,1,1$ and $H$-components $1,c,a$; so they form a basis of $V$. A non-zero rational number can be written as $q=\pm2^e m/m'$ with odd positive integers $m,m'$, and $\cl q=(\pm1)\,c^{\,e}\,\cl{mm'}$. By Proposition~\ref{prop:ind} this class is trivial if and only if  $e$ is even and $(\pm)mm'\equiv1\pmod 8$, that is, if and only if $q$ is a square in $\Q_2$. 
Since every class of $\Q_2^\times/\Q_2^{\times2}$ contains a rational number, we obtain an injective homomorphism $\Q_2^\times/\Q_2^{\times2}\to V$, which is bijective because both groups have order $8$. The Hilbert symbol of $\Q_2$ is non-trivial on the pairs $(-1,-1)$ and $(2,5)$ and trivial on $(-1,2)$, $(-1,5)$, $(2,2)$ and $(5,5)$. 
By Lemma~\ref{lem:formula} the same holds for $b$ on the classes $-1$, $c$, $a$.
\end{proof}

\begin{remark}\label{rem:KSB}
The elements $x$, $y$ of Proposition~\ref{prop:three} and the product $1-xy$ are those used in \cite[Appendix~B]{KS}, and Proposition~\ref{prop:five} is a variant of \cite[Lemma~B.4]{KS}.
In \cite{KS} these computations serve to exclude the possibility that the algebraic part $F\cap\overline\Q$ of $F$ is formally real, after the theorem of Albert, Brauer, Hasse and Noether has been applied to the number fields contained in it. The point of the present arrangement is that Lemma~\ref{lem:small} makes this detour unnecessary: the classes of $3$ and $5$ are determined inside $F$.
\end{remark}

\begin{remark}\label{rem:twokinds}
The proof of Proposition~\ref{prop:three} uses two elements of different nature: $x$ is a sum of two squares while $1+x$ is not; and $-y$ is a sum of two squares whose class $ac$ lies outside $\{1,c\}$. Both are needed. 
For an odd prime $p\equiv3$ or $5\pmod8$, let $b_p$ be the sum of the Hilbert symbols of $\Q$ at the real place and at $p$, regarded as a pairing on the group, of order $8$, of classes of rational numbers modulo those which are positive and squares in $\Q_p$. It has all the formal properties of $b$ used above, namely \textup{(P1)}, \textup{(P3)}, \textup{(P4)}, and for every such  $p\not=3$ it satisfies $\cl3\in\{1,c\}$, because $3$ is then positive and a unit at $p$, and $2$ is not a square modulo $p$; 
for instance $p=11$ and $p=61$ give $\cl3=1$. For $p\equiv3\pmod 8$ there are rational numbers playing the role of $x$ but none playing the role of $y$; for $p\equiv5\pmod8$ it is the other way round. Hence no argument which uses \textup{(P1)}, \textup{(P3)}, \textup{(P4)} and rational expressions in a single element $x$ or $y$ can prove Proposition~\ref{prop:three}.
(Such an imitation obstructs only arguments which can be carried out inside it, that is, arguments whose auxiliary elements, with their prescribed classes, can be found among the rational numbers.)
\end{remark}

 \begin{proof}[Proof of Corollary~\textup{\ref{cor:witt}}]
If the $W$-groups are isomorphic, then $W(F)\cong W(\Q_2)$, as in the proof of Corollary~\ref{cor:W} \cite{MS96}. So we may assume that $W(F)\cong W(\Q_2)$. Then $G_F(2)$ is a Demushkin group of rank $3$ by Theorem~\ref{thm:C}, (iii)$\Rightarrow$(i), and Theorem~\ref{thm:D} gives the assertions on $-1$, $2$, $5$ and on rational numbers. In particular $\cl{-1}\neq1$, so $\sqrt{-1}\notin F$.

The last assertion can also be seen directly. A ring isomorphism maps $1=\langle1\rangle$ to $1$, hence $2\cdot1=\langle1,1\rangle$ to $2\cdot1$. In $W(\Q_2)$ we have $2\cdot1\neq0$, because $-1$ is not a square in $\Q_2$. If $\sqrt{-1}\in F$, then $\langle1,1\rangle\cong\langle1,-1\rangle$ is hyperbolic, and $2\cdot1=0$ in $W(F)$.
\end{proof}

\begin{remark}\label{rem:autW}
Every permutation $\pi$ of the three classes $\cl2$, $\cl5$, $\cl{10}$ of $\Q_2$ gives an automorphism of the ring $W(\Q_2)$. Indeed, $\pi$ extends to an automorphism $t$ of the group $V_{\Q_2}=\{\pm1\}\times H$ with $t(\cl{-1})=\cl{-1}$ and $t(H)=H$. By Lemma~\ref{lem:formula}, $t$ preserves the Hilbert symbol, and Harrison's criterion applies as in the proof of Proposition~\ref{prop:basic}(c). For example, there is an automorphism of $W(\Q_2)$ which exchanges $\langle2\rangle$ and $\langle5\rangle$. Hence the abstract ring $W(F)$ cannot single out the classes of $2$ and $5$; for the fields of Corollary~\ref{cor:witt} this is done by Theorems~\ref{thm:A} and~\ref{thm:D}.
\end{remark}

\section{Valuations}\label{sec:val}
We use standard terminology on valuations \cite{EP}. For a valuation $v$ on a field $F$ we write $\OO_v$, $\mm_v$ and $\Gamma_v$ for its valuation ring, maximal ideal and value group. Recall that $v$ is \emph{$2$-henselian} if it has a unique extension to $F(2)$. Equivalently, Hensel's lemma holds for monic polynomials over $\OO_v$ which split in $F(2)$ \cite{Ko95}; in
particular, a monic quadratic polynomial over $\OO_v$ whose reduction has two distinct roots in the residue field has a root in $\OO_v$.

\subsection{From the Galois group to the valuation}
\begin{theorem}[Koenigsmann and Strommen {\cite[Theorem~1]{KS}}]\label{thm:KS}
Let $F$ be a field with $G_F(2)\cong G_{\Q_2}(2)$. Then there exists a valuation $v$ on $F$ which is $2$-henselian, has residue field $\F_2$, and whose value group $\Gamma_v$ has $v(2)$ as its smallest positive element and satisfies $[\Gamma_v:2\Gamma_v]=2$.
\end{theorem}

By Theorem~\ref{thm:B}, the hypothesis of Theorem~\ref{thm:KS} holds as soon as $G_F(2)$ is a Demushkin group of rank $3$. This proves the implication (i)$\Rightarrow$(iv) of
Theorem~\ref{thm:C}.

\begin{remark}\label{rem:KSroute}
The proof of Theorem~\ref{thm:KS} in \cite{KS} has two parts. In the first part the classes of $-1,2,5$ are shown to form a basis of $V$, the groups $N(d)$ are determined, and the relations $3\sim-5$, $7\sim-1$ are established \cite[Proposition~3.10]{KS}. In the second part the valuation ring is constructed from the group $N(5)$ by computations with norm groups
\cite[Section~4 and Appendix~A]{KS}; this part uses the results of the first part only. 
Theorem~\ref{thm:A} and Theorem~\ref{thm:D} provide the input of the second part for every field $F$ such that $G_F(2)$ is a Demushkin group of  rank~$3$, by arguments which take place in $F$ itself.
\end{remark}

\subsection{From the valuation to the Galois group}
\begin{proposition}\label{prop:converse}
Let $F$ be a field with a valuation $v$ satisfying conditions \textup{(a)--(d)} of Theorem~\textup{\ref{thm:C}(iv)}. Then:
\begin{enumerate}[label=\textup{(\arabic*)}]
\item $F$ has characteristic $0$, $\mm_v=2\OO_v$, and $\OO_v/8\OO_v\cong\Z/8$;
\item the unit squares of $F$ are the elements of $1+8\OO_v$;
\item $V$ consists of the eight distinct classes of $\pm1,\pm2,\pm5,\pm10$;
\item $G_F(2)$ is a Demushkin group of rank $3$.
\end{enumerate}
\end{proposition}
\begin{proof}
We write $\OO=\OO_v$, $\mm=\mm_v$, $\Gamma=\Gamma_v$.

(1) Since $0<v(2)<\infty$, the characteristic of $F$ is not $2$, and it is not an odd prime because the residue field has characteristic $2$. If $x\in\mm$, then $v(x)\ge v(2)$ by (c), so $x\in2\OO$. 
Multiplication by $2^i$ induces isomorphisms $\OO/2\OO\to2^i\OO/2^{i+1}\OO$, so $\OO/8\OO$ has $8$ elements by (b). An integer $n=2^in'$ with $n'$ odd has $v(n)=i\,v(2)$, because $n'\equiv1$ modulo $\mm$; hence $\Z\cap8\OO=8\Z$ and $\Z/8\to\OO/8\OO$ is bijective.

(2) Let $s$ be a unit. By (b), $s=1+2t$ with $t\in\OO$, and $s^2=1+4t(t+1)$. As $t$ or $t+1$ lies in $\mm=2\OO$, we get $s^2\in1+8\OO$. Conversely, let $y\in\OO$. The polynomial $Y^2+Y-2y$ has the distinct roots $0,1$ in the residue field, so by (a) it has a root $Y_0\in\OO$, and $(1+2Y_0)^2=1+8y$.

(3) Since $v(2)$ is the smallest positive element of $\Gamma$, it is not in $2\Gamma$; by (d), $\Gamma=2\Gamma\cup(v(2)+2\Gamma)$. Hence every $x\in F^\times$ can be written as $x=2^es^2w$ with $e\in\{0,1\}$, $s\in F^\times$ and $w$ a unit. By (1) and (2) the class of a unit in $V$ is determined by its residue class modulo $8$, which is that of $1$, $3$, $5$ or $7$, and these four classes are distinct. Moreover $3\sim-5$ and $7\sim-1$, because $-15$ and $-7$ lie in $1+8\OO$. The elements $2w$ with $w$ a unit are not squares, since $v(2)\notin2\Gamma$. This gives the eight classes of the statement.

(4) We compute the classes of quaternion algebras $(u,w)=(u,w)_F$ in $\Br(F)$ for $u,w$ in the basis $-1,2,5$ of $V$. First, $(-1,2)=(-1,5)=0$ because $2=1+1$ and $5=1+4$; consequently $(2,2)=(2,-1)=0$ and $(5,5)=(5,-1)=0$.

Next, $(-1,-1)\ne0$. Otherwise there are $X,Y,Z\in F$, not all zero, with $X^2+Y^2+Z^2=0$; after scaling we may assume that $X,Y,Z\in\OO$ and that one of them is a unit. 
The square of a unit lies in $1+4\OO$ and the square of an element of $\mm$ lies in $4\OO$, so $X^2+Y^2+Z^2$ is congruent modulo $4\OO$ to the number of units among $X,Y,Z$, which is $1$, $2$ or $3$ and does not lie in $4\OO$.

Similarly $(2,5)\ne0$. Otherwise $X^2-2Y^2=5Z^2$ has a solution in $\OO$ with at least one unit entry. By (2) and the identity $(2t)^2=4t^2$, squares of elements of $\OO$ are congruent to $0$, $1$ or $4$ modulo $8\OO$, and to $1$ exactly for units. If $Z$ is a unit, then $X^2-2Y^2\equiv5$, which is impossible since the left-hand side is congruent to one of $0,1,4,6,7,2$. If $Z\in\mm$, then $X^2-2Y^2\equiv0$ or $4$; this forces $X\in\mm$, and then
$2Y^2\equiv0$ or $4$ forces $Y\in\mm$, a contradiction.

Finally $(-1,-1)=(-1,-1)+(-1,5)=(-1,-5)$ and $(2,5)=(2,5)+(2,-1)=(2,-5)$, so that
\[ (-1,-1)+(2,5)=(-2,-5) . \]
The algebra $(-2,-5)$ splits, because $-5=X^2+2Y^2$ has the solution $Y=1$, $X^2=-7$, and $-7$ is a square by (2). Hence $(-1,-1)=(2,5)$. It follows that the classes of quaternion algebras form a group of order $2$, and that the function $\beta$ of Lemma~\ref{lem:recognition} is bilinear with matrix
$\left(\begin{smallmatrix}1&0&0\\0&0&1\\0&1&0\end{smallmatrix}\right)$
in the basis $-1,2,5$; it is non-degenerate. By Lemma~\ref{lem:recognition}, $G_F(2)$ is a Demushkin group of rank $3$.
\end{proof}

This completes the proof of Theorem~\ref{thm:C}. Note that the proof of
Proposition~\ref{prop:converse} determines the quaternion symbol of $F$ on the classes of $-1,2,5$ and thus gives a second proof of Theorem~\ref{thm:D}, which depends on Theorem~\ref{thm:KS}.

\begin{remark}\label{rem:examples}
The fields described in Theorem~\ref{thm:C} are of quite different kinds; see
\cite[Remark~1.1]{KS}. Besides $\Q_2$ there is the henselisation $\overline\Q\cap\Q_2$ of $\Q$ at $2$, a countable field. The field $\Q_2((t^{\Q}))$ of formal power series with exponents in $\Q$ carries a valuation as in \textup{(iv)} with value group $\Q\times\Z$, ordered
lexicographically, so $v$ need not have rank one. The fixed field of a decomposition group at $2$ in the Galois group of the maximal $2$-extension of $\Q$ is $2$-henselian but not henselian. Thus the conditions \textup{(a)--(d)} cannot be strengthened to completeness, rank one or henselianity.
\end{remark}

\subsection{Arithmetically Demushkin fields}
Following \cite{Ef03}, a field $F$ is called \emph{arithmetically Demushkin} (for $p=2$) if there exist a valuation $u$ on $F$ with $2$-divisible value group and a discrete valuation $w$ of rank one on the residue field $E$ of $u$ such that $\chr E=0$, the residue field of $w$ has characteristic $2$, and
\[ 1-\mm_u\subseteq F^{\times2},\qquad 1-4\,\mm_w\subseteq E^{\times2} . \]

\begin{proof}[Proof of Corollary~\textup{\ref{cor:efrat}}]
Let $F$ be a Demushkin field of rank $3$ and $v$ a valuation as in
Theorem~\ref{thm:C}\textup{(iv)}. Since $v(2)$ is the smallest positive element of $\Gamma_v$, the subgroup $\Delta=\Z\,v(2)$ is convex. Let $u$ be the coarsening of $v$ with value group $\Gamma_v/\Delta$, and let $w$ be the valuation induced by $v$ on the residue field $E$ of $u$; 
its value group is $\Delta\cong\Z$ and its residue field is $\F_2$. As $u(2)=0$, we have $\chr E=0$. By \textup{(d)} and $v(2)\notin2\Gamma_v$, the group $\Gamma_v/\Delta$ is $2$-divisible. If $x\in\mm_u$, then $v(x)>3v(2)$, so $1-x\in1+8\OO_v\subseteq F^{\times2}$ by Proposition~\ref{prop:converse}. Finally $\mm_w$ is the image of $\mm_v=2\OO_v$, so every element of $1-4\mm_w$ is the image of an element of $1+8\OO_v$, which is the square of a unit of $\OO_v$. Hence $F$ is arithmetically Demushkin. This answers (Q1) in rank $3$, and (Q2) is Theorem~\ref{thm:B}. We note that the completion of $(E,w)$ is $\Q_2$, in accordance with \cite[Theorem~7.3]{Ef03}.
\end{proof}

\subsection{Absolute Galois groups}
\begin{proof}[Proof of Corollary~\textup{\ref{cor:abs}}]
Suppose that the absolute Galois group $G_F$ of a field $F$ is a Demushkin group of rank $3$.
Then $G_F$ is a pro-$2$ group, so $G_F=G_F(2)$, and $F$ is a Demushkin field of rank $3$. Let $v$ be a valuation as in Theorem~\ref{thm:C}\textup{(iv)}. The polynomial $X^3+X+1$ has no root in $F$: a root would be integral over $\Z\subseteq\OO_v$, hence would lie in $\OO_v$, and its residue class would be a root of $X^3+X+1$ in $\F_2$. So $X^3+X+1$ is irreducible over $F$, and
$F$ has a separable extension of degree $3$. This contradicts the fact that $G_F$ is a pro-$2$ group.
\end{proof}

\begin{remark}\label{rem:core}
Let $F$ be a Demushkin field of rank $3$, fix a valuation $v$ as in
Theorem~\ref{thm:C}\textup{(iv)}, and let $k=F\cap\overline\Q$ be the relative algebraic closure of $\Q$ in $F$. On $\Q$ the valuation $v$ is the $2$-adic valuation, scaled so that $2$ has value $v(2)$. Let $z\in k^\times$ and let $P$ be a non-zero polynomial over $\Q$ with $P(z)=0$. The minimum of the values of the non-zero terms of $P(z)$ is attained at least twice, and comparing two such terms gives $d\,v(z)=e\,v(2)$ with integers $d>0$ and $e$.
Write $e=qd+r$ with $0\le r<d$. Then $\gamma=v(z)-q\,v(2)$ satisfies $d\gamma=r\,v(2)$, so $0\le\gamma<v(2)$; as $v(2)$ is the smallest positive element of $\Gamma_v$, $\gamma=0$. Hence the value group of $v|_k$ is $\Z\,v(2)$, and its residue field is $\F_2$. The residues of successive quotients by powers of $2$ give binary digits, so $\Q$ is dense in $k$ and the completion of $k$ is $\Q_2$; thus $k$ embeds into $\overline\Q\cap\Q_2$. The restriction $v|_k$ is $2$-henselian: a polynomial over $k$ which splits in $k(2)$ and has a simple root modulo $v$ acquires a root in $F$, because $v$ is $2$-henselian, and this root is algebraic over $k$, hence lies in $k$.  
Since \( -7\in 1+8\OO_v\)  is a square in $F$ by Proposition~\ref{prop:converse}, $\sqrt{-7}\in k$, so $k$ is not formally real. Hence Case (A) of \cite[Lemma~3.8]{KS} holds, and the restriction map $G_F(2)\to G_k(2)$ is an isomorphism. Thus the structure described in this paper is already carried by the algebraic numbers in $F$.
\end{remark}

\section{Remarks}\label{sec:final}

\begin{remark}\label{rem:imit}
\emph{The role of Lemma~\textup{\ref{lem:exist}}.} Let $L=\Q(\sqrt2)$, fix a real embedding of $L$ and a prime $\mathfrak p$ of $L$ above $17$; then $L_{\mathfrak p}=\Q_{17}$, and $-1$ and $2$ are squares in $\Q_{17}$. For $u,w\in L^\times$ let $b'(u,w)\in\F_2$ be the sum of the Hilbert symbols of $u,w$ at the chosen real place and at $\mathfrak p$. This defines a pairing on the group $V'$ of classes of elements of $L^\times$ modulo those which are positive and squares in $L_{\mathfrak p}$; by weak approximation $V'$ has order $8$. The pairing $b'$ is symmetric, bilinear and non-degenerate, it satisfies \textup{(P3)} and \textup{(P4)}, and $b'(-1,-1)=1$. Consequently Lemmas~\ref{lem:formula} and~\ref{lem:tri} hold for $(V',b')$,
with $H$ the group of classes of positive elements, and so do  Lemmas~\ref{lem:dich}, \ref{lem:inv} and~\ref{lem:key}, whose proofs use nothing else. 
Moreover $2$ is a square in $L$, and elements $h$ as in Lemma~\ref{lem:circle} exist. 
What fails is the conclusion of Lemma~\ref{lem:exist}: there is no $x\in L$ of type $(g;g')$ in the sense of Definition~\ref{def:type}, since $x>0$ implies $1+x>0$. Therefore the formal properties of the pairing alone do not imply Theorem~\ref{thm:A}. Our proof uses \textup{(P2)} to realise an element $x$ in the norm group of $F(\sqrt{-1})/F$, with $1+x$ outside it. See also Remark~\ref{rem:twokinds}.
\end{remark}

\begin{remark}\label{rem:general}
More generally, \cite[Conjecture~1]{KS} predicts, for every finite extension $K$ of $\Q_p$ containing $\zeta_p$, a valuation-theoretic description of the fields $F$ with $G_F(p)\cong G_K(p)$, and the strong arithmetical variant of the  Elementary Type Conjecture studied in \cite{Ef25} requires that Demushkin groups other than the groups $G_K(p)$ do not occur as maximal pro-$p$ Galois groups.
In the rank-three pro-$2$ setting considered here, Theorems~\ref{thm:B} and~\ref{thm:C} establish both statements.
\end{remark}

\section*{Declaration on the use of AI tools}
The question studied here goes back to \cite{JW89} and \cite{MW92}. The first two authors worked on it for several years without AI tools. In 2026 the work continued in intensive collaboration with the large language models ChatGPT (OpenAI) and Claude (Anthropic), and then together with the third author.
During the investigations which led to this paper, and in the preparation of the manuscript, we  used the models to discuss ideas and approaches, to explore configurations of square classes, to test conjectures on examples, to find polynomial identities and propose simplifications, to check computations, to search the literature, and to help with the writing. 
All mathematical statements and proofs have been checked by the authors, who take full responsibility for the content of the paper.

\end{document}